\RequirePackage{fix-cm}
\documentclass[aap,preprint]{imsart}
\RequirePackage{amsthm,amsmath,amsfonts,amssymb}
\RequirePackage[numbers]{natbib}
\usepackage{graphicx}
\usepackage{url}
\makeatletter
\def\journal@name{}
\def\journal@url{}
\makeatother

\setpkgattr{address}{size}{\normalfont\footnotesize\itshape\mdseries}
\setpkgattr{figurename}{size}{\normalfont\footnotesize\scshape}
\startlocaldefs
\theoremstyle{plain}
\newtheorem{theorem}{Theorem}[section]
\newtheorem{lemma}[theorem]{Lemma}
\newtheorem{proposition}[theorem]{Proposition}
\newtheorem{corollary}[theorem]{Corollary}
\theoremstyle{definition}

\numberwithin{equation}{section}
\newcommand{\E}{\mathbb E}
\newcommand{\R}{\mathbb R}
\newcommand{\KL}{D_{\mathrm{KL}}}
\endlocaldefs

\begin{document}
\begin{frontmatter}
\title{Variance scaling of Elo ratings\\ under rating-based matching}
\runtitle{Variance scaling of Elo ratings}
\runauthor{W. Nozawa}
\begin{aug}
\author[A]{\fnms{Wataru}~\snm{Nozawa}\ead[label=e1]{nozawa@fukuoka-u.ac.jp}}
\address[A]{Department of Economics, Fukuoka University, \printead{e1}}
\end{aug}
\begin{abstract}
Elo ratings can serve both to select opponents and to forecast game
outcomes, and the outcomes of the selected games update the ratings.
We show how this feedback lets the matching rule shape the scale of the
ratings and, in turn, the accuracy of forecasts across the population.
In a finite population with fixed, bounded \mbox{skills} and
Bradley--Terry outcomes, each round divides the players at random into
batches of mean size \(B\) and pairs neighbours within each batch in
an overall virtual order by rating band, with independent uniform
positions within bands. Thus \(B=2\) gives a uniform perfect matching,
and larger batches bring opponents closer in this order on average.
At a fixed gain and under a sufficient condition on the band width,
the expected population variance is of order \(B^2\) under every invariant law,
even when all skills are identical, and of order \(\min(t,B^2)\) after
\(t\ge1\) rounds from zero ratings. At stationarity, the mean absolute
rating gap and mean excess log loss are of order one on played games.
Under the width condition, uniformly sampled pairs evaluated at the
same ratings have a mean absolute gap of order \(B\). Their mean excess
log loss has the same order for sufficiently large \(B\).
Rank-cut counts and Lyapunov drift give variance bounds uniform over
population sizes and skill arrays with a common bound, at fixed model
parameters. An invariant law exists for every positive gain \(K\),
logistic slope \(\beta\), and mean boundary spacing. It is unique,
with Ces\`aro convergence, when
\(K\beta\le4\).
\end{abstract}
\end{frontmatter}
\lefthyphenmin=3 \righthyphenmin=3
\hyphenation{stationarity}

\section{Introduction}\label{sec:introduction}

\subsection{How matching shapes the rating scale}

Elo ratings~\cite{Elo1978} can serve two purposes at once. A matchmaker
can use them to select opponents of similar rating, and the same ratings
give a forecast for a game between any two players. Each game then
updates the ratings that select future opponents. This feedback matters
for prediction. At a fixed logistic slope, a rating difference is
proportional to the predicted log odds of a win, so a change in the
scale of the ratings changes the forecasts even if it leaves the
ranking intact. We ask two questions. How does the matching rule shape
the rating scale? And what does an evaluation on the games that are
played tell us about forecasts across the population?

How tightly to match by skill is a practical design choice. In
\emph{Call of Duty}'s core multiplayer modes, skill percentiles are
one input to lobby formation, and the underlying skill scores are
used to balance teams. In a 2024 North American test in
\emph{Modern Warfare III}, Activision reported that fewer players
returned within 14 days under looser skill constraints than under
the standard configuration~\cite[pp.~8--9, 14--15]{Activision2024}.

The scale of the ratings can itself change under adaptive comparison.
In the Math Garden system, where current ratings guide the selection
of practice items, Hofman et al.~\cite{HofmanEtAl2020} document an increase over
time in the spread of the ratings of subtraction items, and Bolsinova,
Gergely and Brinkhuis~\cite{BolsinovaGergelyBrinkhuis2026} find
such inflation in simulations with adaptive item selection when learner
and item ratings are both updated. We study how matching shapes the
scale of ordinary Elo ratings in a model where all players have the
same role.

In our model the strength of rating-based matching is a single
parameter, the mean batch size \(B\), and the skills and the update
rule are held fixed. In each round the players arrive in a uniformly
random order, and the list is split into consecutive batches of about
\(B\) players. Each batch is ordered by rating band, keeping arrival
order within a band, and neighbours in this order are paired. In the arrival interpretation, \(B\) is the average number of
arrivals collected per batch. At \(B=2\) the result is a uniform perfect
matching. Larger batches let the matchmaker pair players who are
closer in the overall virtual order of Section~\ref{sec:batches},
in which positions within each band are randomized independently of
the batch allocation. The correlation \(\rho_{\mathrm{rank}}\) of
opponents' ranks in this virtual order satisfies
\(1-\rho_{\mathrm{rank}}\asymp B^{-2}\)
(Proposition~\ref{cor:rank-correlation}).

Our central insight is that the batch size governs the order of the rating spread. Under
a sufficient condition on the width of the rating bands, the rating of
a uniformly sampled player has stationary standard deviation of order
\(B\). This holds uniformly over population sizes and skill
configurations, and in particular when all players have the same
skill, so that every true win probability is one half. From zero
ratings the expected population variance is of order \(\min(t,B^2)\)
after \(t\) rounds, reaching its stationary order of magnitude on the
time scale \(B^2\).

At stationarity, the mean absolute rating gap is of order one on
played games for every \(B\). Under the width condition, uniformly
sampled pairs evaluated at the same ratings have a mean absolute rating
gap of order \(B\). At the fixed logistic slope, their mean absolute
predicted log odds are therefore of order \(B\), while the true log
odds stay bounded. We
measure forecast accuracy by the mean excess log loss relative to
forecasts based on the true skills. At stationarity this loss is of
order one on played games for every \(B\), and of order \(B\) on
uniformly sampled pairs for sufficiently large \(B\) under the same
condition. An evaluation on played games alone can therefore miss a
substantial loss of accuracy on pairs drawn across the population. The
scale of the raw ratings can differ across batch sizes at fixed skills.

The simulations in Section~\ref{sec:numerics} illustrate these orders.
With 1024 players whose skills are equally spaced in \([-1,1]\), we fix
the gain, logistic slope and band spacing, and vary \(B\) from 2 to 64.
The estimated stationary variance rises from 0.737 to 125.962. Mean
excess log loss changes from 0.064 to 0.076 nats per game on played games
and from 0.064 to 3.073 on uniformly sampled pairs. In a separate
simulation with identical skills, the variance estimate at \(B=64\)
is 117.682.

\subsection{Main results and proof ideas}

Consider an even population of \(N\ge4\) players with fixed skills,
centered and bounded in absolute value by \(\tau\). In each round, the
players are allocated uniformly at random to \(q\) batches of
prescribed, nearly equal even sizes, where \(2\le q\le N/2\) and
\(B=N/q\). Fresh Poisson boundaries with mean spacing \(\delta>0\)
partition the rating axis into bands shared by all batches.
Conditional on the ratings and bands, each player draws an independent
uniform virtual location in the band containing their rating, and
players are paired consecutively in virtual order within each batch.
This rule has the same law as the arrival description above
(Appendix~\ref{app:arrival-equivalence}). The bands make the matching
probabilities continuous in the rating state and give each perfect
matching positive probability at every state
(Lemma~\ref{lem:matching-regularity}). Outcomes follow the binary
Bradley--Terry model~\cite{BradleyTerry1952}. The true win
probabilities and the Elo forecasts use the same logistic slope
\(\beta>0\), and all players update simultaneously with a fixed gain
\(K>0\).

Write \(V_N\) for the expected population variance under an invariant
law and \(V_N(t)\) for the expected population variance after \(t\)
rounds from zero ratings. Let \(\rho_{\mathrm{rank}}\) be the
correlation of opponents' ranks in the overall virtual order.
Proposition~\ref{cor:rank-correlation} gives an exact formula for it,
which depends only on the batch sizes. Under the sufficient width
condition \eqref{eq:width-W}, Theorems~\ref{thm:stationary-scale}
and~\ref{thm:zero-start-scale} give
\[
 V_N\asymp B^2\asymp(1-\rho_{\mathrm{rank}})^{-1},\qquad
 V_N(t)\asymp\min(t,B^2)
 \quad\text{for every integer } t\ge1.
\]
The comparisons are uniform over population sizes, batch counts and
admissible skill arrays, for fixed model parameters, a common skill
bound and common width-condition data. The stationary estimates hold
under every invariant law, and the upper bounds hold for every
\(\delta>0\). The same theorems give the corresponding orders for every fixed
positive moment of the absolute ratings. Condition~\eqref{eq:width-W}
uses a bound on the penalty from rating gaps and requires a positive
margin after accounting for virtual displacement. Either of two
explicit tests implies it. Test~\eqref{eq:width-D} bounds \(\delta\) by
the smallest conditional standard deviation of an update. The threshold
in test~\eqref{eq:width-N} is independent of the skill bound.

Proposition~\ref{prop:relative-gaps} shows that the mean absolute
rating gap on played games is bounded above and away from zero, at
stationarity and at every positive integer time from zero, for every
\(\delta>0\). Under \eqref{eq:width-W}, the corresponding orders for a
uniform pair of distinct players are \(B\) and \(\min(\sqrt t,B)\).
The excess log loss bounds in Propositions~\ref{prop:identification}
and~\ref{prop:population-accuracy} transfer this comparison to
prediction. At stationarity the loss on played games is of order one
for every \(\delta>0\), and the loss on uniform pairs is of order \(B\)
for sufficiently large \(B\) under \eqref{eq:width-W}.

The proofs start from the conservation of total rating. The combined
rating of a set of players changes only through games with one player
inside the set and one outside, so the number of games crossing a cut
controls the transfers between the two parts of the population. For a
cut in the overall virtual order, a batch contributes exactly one
crossing game if it has an odd number of players on one side, and none
otherwise. Given the ratings and virtual locations, the mean number
of crossings after virtual rank \(k\) is of order \(\min(k,N-k,q)\).
The lower bound extends to cuts defined by
arbitrary label sets (Lemma~\ref{lem:rank-cuts}). Applied to cuts in
the actual rating order, it gives the upper Lyapunov drift estimate of
Lemma~\ref{lem:cosh-drift}. For the lower bounds on the scale we use a
quadratic potential with a clipped derivative, which separates the gain
from outcome noise from the cost of matching across rating gaps.
Condition~\eqref{eq:width-W} leaves a positive margin after the cost
of virtual displacement, and the ordering within batches controls the
remaining cost. A single lower drift estimate
(Lemma~\ref{lem:lower-drift}) then gives both the stationary and the
zero-start lower bounds.

An invariant law exists for every \(K,\beta,\delta>0\)
(Theorem~\ref{thm:existence}). The proof follows the drift and
tightness argument of Cortez and
Tossounian~\cite[Theorems~2.5 and~3.1]{CortezTossounian2026}, with the
cut-crossing drift in place of their estimate for a sequential model
with fixed sampling probabilities, and with continuity of the matching
probabilities giving the Feller property. When \(K\beta\le4\), the
invariant law is unique (Theorem~\ref{thm:uniqueness}). We replay the
matches and outcomes of one chain from a second initial state, show
that the replay law is absolutely continuous with respect to the
genuine path law from that state (Lemma~\ref{lem:replay}), and apply
the asymptotic coupling criterion of Hairer, Mattingly and
Scheutzow~\cite[Corollary~2.2]{HairerMattinglyScheutzow2011}. The
replay also transfers ergodic averages to chains started from any fixed
centered rating state. The empirical Ces\`aro laws converge almost
surely to the invariant law, and their expectations converge to the
same law, weakly and for continuous test functions of polynomial
growth.

The remaining results separate several senses in which a rating system
can perform well (Section~\ref{sec:implications}). Balanced games are
informative about the skill difference of the two opponents. As
normalized mean per-game information approaches its maximum, the
information in the unit direction of the centered skill vector tends
to zero if the skill variance stays bounded away from zero
(Proposition~\ref{prop:information}). The population objective for
fitting a Bradley--Terry model to the stationary Elo forecasts on
played games uniquely identifies the centered skill vector
(Proposition~\ref{prop:identification}), and every player's mean forecast
on played games agrees with that player's mean win probability, although
calibration conditional on the signed rating gap fails
(Corollary~\ref{cor:played-calibration}). Across the
population, the mean squared error of the raw ratings is
\(V_N(1+O(B^{-1}))\) under \eqref{eq:width-W}, and an exact
decomposition separates the mismatch of scale from imperfect
correlation with the skills
(Proposition~\ref{prop:population-accuracy}). In the simulations the
raw error rises alongside the rating--skill correlation, while the
error after an optimal fixed rescaling falls.

\subsection{Relation to previous work}

Glickman and Jones~\cite{GlickmanJones2025} review paired-comparison
models and rating systems. Aldous~\cite{Aldous2017} studies the Elo
Markov chain with uniformly sampled pairs, including convergence
to a unique invariant law under his assumptions. Cortez and
Tossounian~\cite{CortezTossounian2026} establish exponential convergence
in 2-Wasserstein distance for a sequential Elo chain with uniformly
sampled pairs, under their assumptions and an initial moment
condition. They also give a population-uniform small-gain bound of
order the square root of the gain on stationary mean absolute rating
error relative to skills. Olesker-Taylor and
Zanetti~\cite{OleskerTaylorZanetti2024} give graph-dependent accuracy
bounds for time-averaged projected Elo on exogenous comparison graphs,
including parallel games. In these models the comparison law is
specified independently of the current ratings. In our chain the matching law
depends on the current ratings, and we vary the strength of this
dependence at a fixed gain. The stationary linear balance and quadratic
estimate in Proposition 4.1 and Lemma 4.2 of~\cite{CortezTossounian2026}
have counterparts here (Lemma~\ref{lem:stationary-balances}).

Jabin and Junca~\cite{JabinJunca2015} study limited-range interactions
in kinetic equations for ratings and show that groups with different
rating offsets can emerge depending on initial conditions. We study
a finite population with fixed skills, unprojected updates at fixed
gain and random batches in each round. Our results give
population-uniform moment bounds at stationarity and at finite times.

For the adaptive learning systems mentioned above, the Urnings
algorithm of Bolsinova et al.~\cite{BolsinovaEtAl2022} modifies the
transitions to preserve a prescribed invariant distribution under
adaptive comparison selection. We retain ordinary Elo and derive
finite-population scale laws for stationary and transient dispersion,
separating the gaps on played games from those on uniform pairs.

The distinction between information on a single comparison and
information about the skill vector is related to paired-comparison
design and estimation. Gra{\ss}hoff and Schwabe~\cite{GrasshoffSchwabe2008}
show that optimal Bradley--Terry designs depend on the skill
configuration. Shah et al.~\cite{ShahEtAl2016} characterize the
dependence of minimax estimation error on comparison graph topology
in a fixed-design setting. We study the information generated by an
endogenous comparison rule and identify skills at the level of a
stationary fitting objective.

Section~\ref{sec:model} introduces the model and matching geometry.
Section~\ref{sec:stationarity} establishes existence, uniqueness and
Ces\`aro convergence under the respective conditions.
Section~\ref{sec:scale} gives the scale and gap estimates.
Section~\ref{sec:implications} studies information, prediction,
calibration and rating accuracy. Section~\ref{sec:numerics}
provides numerical illustrations. Section~\ref{sec:concluding}
discusses open questions, and Appendix~\ref{app:tech}
gives auxiliary proofs.


\section{Model and matching geometry}\label{sec:model}
Players are paired within random batches. The order of the virtual
locations yields bounds on how many games cross a cut and an exact
formula for the correlation of opponents' ranks.

\subsection{Skills, forecasts and updates}\label{sec:skills}
Fix an even population of \(N=2m\ge4\) players. Player \(i\) has a fixed
skill \(\theta_i\) and an initial rating \(R_{i,0}\). We normalize the
skills and initial ratings so that
\[
 \sum_{i=1}^N\theta_i=0,\qquad \sum_{i=1}^N R_{i,0}=0.
\]
We assume \(|\theta_i|\le\tau\) for a fixed \(\tau>0\), with no restriction
on the distribution or spacing of the skills. The centering conditions
amount to choosing the origins of the skill and rating scales, since win
probabilities and Elo forecasts depend on differences and the matching
rule below is invariant in law under common translations of ratings.

Time proceeds in rounds \(t=0,1,\ldots\). Given the rating vector
\(R_t=(R_{i,t})_{i=1}^N\) at the start of round \(t\), the players are first
partitioned into pairs according to the matching rule in
Section~\ref{sec:batches}. Each pair then plays one game, with no draws.
The Bradley--Terry win probability and the Elo forecast use the same
logistic function with slope parameter \(\beta>0\),
\begin{equation}\label{eq:probabilities}
\begin{gathered}
 p_\beta(x)=\frac{1}{1+e^{-\beta x}},\\
 p_{ij}=p_\beta(\theta_i-\theta_j),\qquad
 \widehat p_{ij,t}=p_\beta(R_{i,t}-R_{j,t}).
\end{gathered}
\end{equation}
The skill bound gives \(a\le p_{ij}\le1-a\), where
\(a=p_\beta(-2\tau)>0\).
For a matched pair \(\{i,j\}\), let \(W_{ij,t}\) indicate a win by \(i\)
over \(j\), with \(W_{ji,t}=1-W_{ij,t}\). Conditional on the history
through the selection of the matching, outcomes are independent across
games, with win probabilities \(p_{ij}\).

At the end of the round, all ratings are updated simultaneously. With a
common fixed gain \(K>0\), the new rating of player \(i\), whose opponent
is \(j\), is
\begin{equation}\label{eq:elo}
 R_{i,t+1}=R_{i,t}+K(W_{ij,t}-\widehat p_{ij,t}).
\end{equation}
Write \(\Delta R_{i,t}=R_{i,t+1}-R_{i,t}\). For each matched pair,
\(\Delta R_{j,t}=-\Delta R_{i,t}\). Thus each rating changes by at most
\(K\), and the population sum is conserved. The rating process has state
space
\[
 \mathcal H_0=\{r\in\R^N:\sum_{i=1}^N r_i=0\}.
\]
We suppress the time subscript when discussing a single round, retaining
the player indices.

\subsection{Random-batch matching with Poisson bands}\label{sec:batches}
Choose the number of batches \(q\), an integer with \(2\le q\le m\),
and let \(B=N/q\) be the mean batch size. All batch sizes are even and
as nearly equal as possible. If \(m\) is divisible by \(q\), all batches
have size \(B\). Otherwise, use the two even sizes immediately below
and above \(B\), with the number of batches of each size chosen so
that their sizes sum to \(N\). For example, with \(N=24\), we form
four batches of size 6 when \(q=4\), and three batches of size 4 and
two of size 6 when \(q=5\). Write \(n_g\) for the size of batch \(g\),
so that \(\sum_{g=1}^q n_g=N\). Arrange the batch sizes in a fixed order.

\pagebreak[3]
Given the rating vector \(R_t\), construct the matching in round \(t\)
as follows.
\begin{enumerate}
\item \textbf{Batch allocation.} Choose uniformly among all
allocations of the player labels to the \(q\) batches with prescribed
sizes \(n_1,\ldots,n_q\).

\item \textbf{Virtual locations.} Independently of the batch allocation,
draw a homogeneous Poisson point process \(\Pi_t\) of intensity
\(1/\delta\) on the rating axis \(\R\), where \(\delta>0\). Its points
partition the axis into intervals closed on the left and open on
the right, which we call \emph{bands}. All batches use the same bands.
Given the ratings and bands, draw the \emph{virtual location}
\(Z_{i,t}\) of each player \(i\) uniformly in the band containing
\(R_{i,t}\). These draws are independent across players and independent
of the batch allocation.

\item \textbf{Pairing.} Within each batch, sort the players by increasing
virtual location and pair them consecutively. If \(i_{g,1},\ldots,i_{g,n_g}\)
is the resulting order in batch \(g\), the perfect matching is
\[
 M_t=\bigcup_{g=1}^q
 \left\{\{i_{g,2h-1},i_{g,2h}\}:1\le h\le n_g/2\right\}.
\]
Write \(M_t(i)\) for the opponent of player \(i\), and \(M\) for the
matching when the round is understood.
\end{enumerate}

To interpret the rule in terms of arrivals, draw a uniform random
arrival order independently of the Poisson boundaries and split the
list into consecutive batches of the prescribed sizes. Order each
batch by rating band, preserving arrival order within each band.
Conditional on the ratings and bands, this gives the same matching
law as the virtual-location rule. Appendix~\ref{app:arrival-equivalence}
constructs both procedures from common random draws so that their
matchings agree almost surely.

Each round uses fresh randomness for the batch allocation, the Poisson
boundaries, and the within-band draws. Game outcomes and updates follow
Section~\ref{sec:skills}, with Elo forecasts evaluated at the actual
ratings \(R_t\). The rating process is a time-homogeneous Markov chain
on \(\mathcal H_0\).

For later use, the batch sizes satisfy
\[
 \frac B2\le n_g\le2B,\qquad
 n_g\le2\lceil m/2\rceil\le\frac{2N}{3}.
\]
Conditional on the ratings, two players with ratings \(R_{i,t}\) and
\(R_{j,t}\) belong to the same band with probability
\[
 e^{-|R_{i,t}-R_{j,t}|/\delta}.
\]
Thus, \(\delta\) sets the scale of rating differences over which the
random order within a band can determine the relative order of two
players. In our analysis, the primary role of the Poisson bands is to
ensure that the matching probabilities depend continuously on the
rating vector, as shown in Lemma~\ref{lem:matching-regularity}(i).

We focus on \(B\) as the main parameter governing the strength of
rating-based matching. When \(B=2\), every batch contains two players,
so the uniform allocation gives a uniform perfect matching. Larger
batches allow the rating-based ordering to operate over a larger pool
of potential opponents. Section~\ref{sec:geometry} quantifies this
effect through the correlation of opponents' virtual ranks.

\pagebreak[3]
\subsection{Virtual locations, cuts and rank correlation}\label{sec:geometry}
How does batch size affect the association between opponents' ranks?
Sorting all players by their virtual locations gives their
\emph{virtual ranks}. Proposition~\ref{cor:rank-correlation} gives an
exact formula for the correlation between opponents' virtual ranks.
It depends only on the batch sizes, and its difference from one is of
order \(B^{-2}\). The calculation uses the independence built into the
matching rule. Conditional on \(R\) and \(Z=(Z_i)_{i=1}^N\), the ranks
are fixed and the batch allocation is still uniform. We can therefore
average squared rank gaps between opponents over the batch allocation.

To use the virtual locations to study actual rating gaps, we first
control the \emph{displacement} \(|Z_i-R_i|\). Replacing the actual
ratings of two opponents by their virtual locations changes the gap by
at most the sum of their displacements. The next lemma gives the common
law of these displacements, which enters the scale and opponent-gap
estimates in Section~\ref{sec:scale}.

\begin{lemma}[Virtual displacement]\label{lem:virtual-displacement}
Conditional on \(R\), each displacement \(|Z_i-R_i|\) has the same law,
which depends only on \(\delta\). A random variable \(T\) with this law
has unbounded support and satisfies
\[
 \E T=\frac{2\delta}{3},\qquad \E T^2=\delta^2.
\]
\end{lemma}

\begin{proof}
Conditional on \(R\), the distances \(L\) and \(D\) from \(R_i\) to the
left and right Poisson boundaries are independent exponentials of mean
\(\delta\). Hence \(|Z_i-R_i|\) has the law of \(|U(L+D)-L|\), where
\(U\) is uniform on \([0,1]\) and independent of \(L,D\). This law depends
only on \(\delta\).

Given \(L+D\), the offset \(L\) is uniform on \([0,L+D]\) because the joint
density of \(L,D\) is constant at a fixed sum. The offsets \(L\) and
\(U(L+D)\) are therefore conditionally independent and uniform on that
interval. The two triangles in the unit square where the offsets differ
by more than a fraction \(x\) of the interval length give
\[
 \mathbb P\bigl(T>x(L+D)\mid L+D\bigr)=(1-x)^2,\qquad 0\le x\le1,
\]
where we realize \(T\) as \(|U(L+D)-L|\). Integrating gives conditional
first and second moments \((L+D)/3\) and \((L+D)^2/6\), respectively.
Taking expectations yields the stated moments, since
\(\E(L+D)=2\delta\) and \(\E[(L+D)^2]=6\delta^2\). Taking \(x=1/2\)
shows that \(T\) exceeds half the band length with conditional probability
\(1/4\). Since the band length has unbounded support, so does \(T\).
Because the Poisson boundaries are shared, the displacements can be
dependent conditional on \(R\).
\end{proof}

The virtual order also lets us count games between the players on
either side of a rank cut. Lemma~\ref{lem:rank-cuts} gives a lower
bound that applies to any partition of the player labels into two
nonempty sets. Section~\ref{sec:stationarity} uses this bound for cuts
of the actual rating order to control the drift of the rating process.

For a set \(S\) of player labels, the \emph{cut determined by \(S\)} is
the partition of the labels into \(S\) and its complement. A game
\emph{crosses} this cut if exactly one label in its matched pair belongs
to \(S\). For \(1\le k<N\), the \emph{cut after virtual rank \(k\)} is the
cut determined by the labels with virtual rank at most \(k\).
Let \(X_k\) count the games crossing this cut.

\begin{lemma}[Games crossing a cut]\label{lem:rank-cuts}
\textup{(i)} For every allocation, a batch with an odd number of labels
on one side of a cut contains at least one crossing game. For the cut
after virtual rank \(k\), the crossing count \(X_k\) equals the number
of batches with an odd number of labels among the first \(k\) virtual
ranks, and \(X_k\le\min(k,N-k,q)\).

\textup{(ii)} Given \(R,Z\), fix any set of \(k\) player labels. The
expected number of games crossing its cut, averaged over the batch
allocation, is at least \(\min(k,N-k,q)/8\). In particular,
\begin{equation}\label{eq:cut}
 \frac{\min(k,N-k,q)}{8}\le
 \overline X_k\le\min(k,N-k,q),
 \qquad \overline X_k=\E[X_k\mid R,Z].
\end{equation}
\end{lemma}

\begin{figure}[t]
\centering
\includegraphics[width=.96\linewidth]{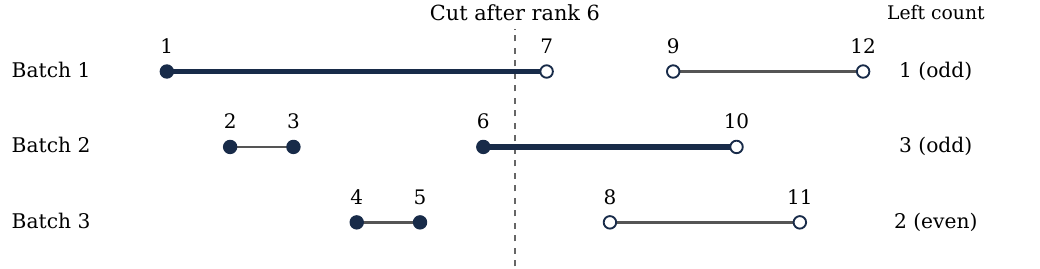}
\caption{A realized allocation to three batches of four players. Numbers
are global virtual ranks. The cut is after rank 6. Within each batch the
players are paired consecutively in their virtual order. Batches 1 and 2
contain odd numbers of ranks from the left of the cut, and each contributes
one crossing (heavy line). Batch 3 contributes none. Thus \(X_6=2\) in
this realization.}
\label{fig:rank-cut}
\end{figure}

\begin{proof}
For (i), a game contributes one label to the count on a given side of
the cut exactly when it crosses the cut. Every other game contributes
zero or two. Thus an odd count forces a crossing. For the cut after
virtual rank \(k\), the labels on the first side form an initial block
in each batch. Consecutive pairing gives exactly one crossing when the
block has odd size and none when it has even size
(Figure~\ref{fig:rank-cut}). Each crossing uses one label from each side,
and each batch contributes at most one crossing.

For (ii), we bound the probability of an odd count in each batch and
then sum over the batches. Fix \(R,Z\) and the cut. Let \(S\) be its
smaller side, choosing either side if they have equal size, and put
\(s=|S|=\min(k,N-k)\). Since each batch has even size, its counts on
the two sides of the cut have the same parity. All probabilities below
are conditional on \(R,Z\).

Represent the uniform allocation by a uniform permutation of the labels
into numbered slots, with \(n_g\) slots in batch \(g\). Each allocation
arises from \(\prod_{g=1}^q n_g!\) permutations. Before revealing the
labels, fix a batch \(g\), list its slots and the slots outside it in
fixed orders, and pair corresponding slots until the shorter list is
exhausted. The slots outside batch \(g\) include those of at least one
other batch. Thus both lists have at least \(B/2\) slots, so at least
\(B\) slots belong to these pairs.

Call a slot pair \emph{mixed} if exactly one of its labels belongs to
\(S\), and let \(F\) be the event that there is a mixed pair. Conditional
on the unordered contents of each pair and the labels in the unpaired
slots, all orientations of the pairs are equally likely. On \(F\),
choose a mixed pair using a fixed order of the pairs. With all other
orientations fixed, its two equally likely orientations give opposite
parities for the count in batch \(g\). Thus the probability of an odd
count is at least \(\tfrac12\mathbb P(F)\).

To bound \(\mathbb P(F)\), reveal the slots of the labels in \(S\) in
a fixed order. Let \(J\) be the index of the first reveal of a paired
slot, with \(J=\infty\) if none is revealed. Until that reveal, all
paired slots are still available. Each reveal therefore hits a paired
slot with conditional probability at least \(B/N=1/q\). Hence
\[
 \mathbb P(J\le s)\ge 1-(1-1/q)^s\ge \frac{s}{q+s},
\]
where the last inequality follows from \(1-1/q\le e^{-1/q}\) and
\(e^{s/q}\ge1+s/q\).

Suppose that \(J=j\), so that the \(j\)th reveal is the first to reach
a paired slot. Both slots in that pair were unrevealed before step
\(j\). Since step \(j\) reveals just one slot, its partner is still
unrevealed afterward. Given the first \(j\) reveals, its occupant is
uniform among the \(N-j\) unrevealed labels, of which \(N-s\) lie
outside \(S\). Consequently,
\[
 \mathbb P(F)\ge
 \sum_{j=1}^s\mathbb P(J=j)\frac{N-s}{N-j}
 \ge \tfrac12\mathbb P(J\le s).
\]
The probability of an odd count in batch \(g\) is therefore at least
\(s/[4(q+s)]\). Summing over the \(q\) batches and using (i) gives an
expected crossing count of at least
\(qs/[4(q+s)]\ge\min(s,q)/8\). This proves (ii) and \eqref{eq:cut}.
\end{proof}

Sample a \emph{uniformly oriented game} by drawing a label \(i\)
uniformly, independently of the round, and taking \(j=M(i)\).
Write \(r_i\) and \(r_j\) for the two players' virtual ranks and
\(\rho_{\mathrm{rank}}\) for their Pearson correlation.

The games in Figure~\ref{fig:rank-cut} illustrate how the matching
pairs consecutive ranks within each batch. In a batch of size \(n\),
these rank gaps are of order \(N/n\) on average. Since a uniform rank
has variance of order \(N^2\), this suggests that \(1-\rho_{\mathrm{rank}}\)
is of order \(B^{-2}\).

\begin{proposition}[Virtual rank correlation]\label{cor:rank-correlation}
For the stated batch design,
\begin{equation}\label{eq:rank-correlation}
 1-\rho_{\mathrm{rank}}
 =\frac{6}{N-1}\sum_{g=1}^q\frac{n_g}{N}
  \frac{2N-n_g+2}{(n_g+1)(n_g+2)}
 \asymp B^{-2}.
\end{equation}
The same formula holds for the correlation conditional on \(R,Z\).
In particular, if all batches have size \(B\), then
\[
 1-\rho_{\mathrm{rank}}
 =\frac{6(2N-B+2)}{(N-1)(B+1)(B+2)}.
\]
\end{proposition}

\begin{proof}
Fix \(R,Z\). The virtual ranks in a batch of size \(n\) form a uniform
\(n\)-element subset \(U_1<\cdots<U_n\) of \(\{1,\ldots,N\}\).
Put \(U_0=0\) and \(U_{n+1}=N+1\). The \(n+1\) gaps
\(U_{\ell+1}-U_\ell\) are positive integers with sum \(N+1\).
Conversely, the partial sums of any such gap vector recover a unique
subset. Thus the gap vector is uniform over all such vectors, and
the gaps are exchangeable. Each gap has mean \((N+1)/(n+1)\) and the
same second moment as the first gap \(U_1\). In particular, this
second moment is common to all games in the batch.

For \(0\le d\le N-n\), the event \(U_1>d\) means that all \(n\)
sampled ranks exceed \(d\). Using
\(\binom{U_1+1}{2}=\sum_{d=0}^{U_1-1}(d+1)\), we obtain
\[
 \E\binom{U_1+1}{2}
 =\frac{1}{\binom Nn}\sum_{d=0}^{N-n}(d+1)\binom{N-d}{n}
 =\frac{\binom{N+2}{n+2}}{\binom Nn}.
\]
The last sum counts the \((n+2)\)-element subsets of
\(\{1,\ldots,N+2\}\) by their second smallest element, \(d+2\).
There are \(d+1\) choices below it and \(N-d\) elements above it.
Hence
\[
 \E U_1^2=2\,\E\binom{U_1+1}{2}-\E U_1
 =\frac{(N+1)(2N-n+2)}{(n+1)(n+2)}.
\]

The uniformly sampled endpoint belongs to batch \(g\) with probability
\(n_g/N\). Averaging the common second moment within each batch gives
\[
 \E[(r_i-r_j)^2\mid R,Z]
 =\sum_{g=1}^q\frac{n_g}{N}
  \frac{(N+1)(2N-n_g+2)}{(n_g+1)(n_g+2)}.
\]
Both endpoint ranks are uniform on \(\{1,\ldots,N\}\), even conditional
on \(R,Z\) and the allocation, because the opponent map permutes the
labels. They have the same mean and variance \((N^2-1)/12\), so
\[
 \E[(r_i-r_j)^2]=\frac{N^2-1}{6}(1-\rho_{\mathrm{rank}}).
\]
The same identity holds for the conditional expectation and conditional
correlation given \(R,Z\). Since the conditional squared gap above is
constant in \(R,Z\), both correlations give \eqref{eq:rank-correlation}.
Finally, \(B/2\le n_g\le2B\) and \(n_g\le N\) make the fraction
\((2N-n_g+2)/[(n_g+1)(n_g+2)]\) of order \(N/B^2\), uniformly over
the batches. The weights \(n_g/N\) sum to one, yielding the stated order.
\end{proof}

For \(B=2\), the two virtual ranks form a uniform ordered pair of
distinct ranks, giving the finite-population correlation
\(\rho_{\mathrm{rank}}=-1/(N-1)\). More generally,
\eqref{eq:rank-correlation} depends only on the batch sizes. It measures
the association between opponents' virtual ranks. The association
between their actual rating values also depends on the rating state
and the placement of the bands.

\subsection{Population dispersion and sampling conventions}\label{sec:measures}
We measure the spread of ratings across the population by the expected
population variance, both at stationarity and at finite times. We also
compare actual opponents with uniformly sampled pairs. To define these
quantities, we specify how we average over rating states and how we
sample pairs.

For an invariant law \(\pi\), let \(\E_\pi\) denote expectation over the
rating state with law \(\pi\). For a fixed initial state \(x\), let
\(\E_x\) denote expectation for the process started at \(x\), including
the independent draw of a uniform endpoint when one is used. At
stationarity and at time \(t\), respectively, define
\begin{equation}\label{eq:variance}
 V_N=\E_\pi\!\left[\frac1N\sum_{i=1}^N R_i^2\right],
 \qquad
 V_N(t)=\E\!\left[\frac1N\sum_{i=1}^N R_{i,t}^2\right].
\end{equation}
In the second expression, the initial state is understood. The ratings
sum to zero in every state, so the average squared rating is
the population variance. Theorem~\ref{thm:existence} establishes
existence and moment bounds for invariant laws, and
Theorem~\ref{thm:uniqueness} gives a sufficient condition for uniqueness.

For actual opponents, \(\E_M\) denotes expectation over a rating state
with law \(\pi\) and a fresh uniformly oriented game, including its
outcome. For comparison, \(\E_U\) denotes expectation over a rating
state with the same law \(\pi\) and a uniform ordered pair of distinct
player labels drawn independently of the state and the matching. The
uniform pair is used only to evaluate quantities at the sampled state.
At a finite time \(t\), we apply the corresponding sampling rule to
the rating state after \(t\) completed rounds.

Conditional on the realized rating state, virtual locations, and
matching, each endpoint of a uniformly oriented game is uniform on the
player labels. The first endpoint is drawn uniformly, and the second
is its image under the opponent map, which permutes the labels. Each
endpoint of a uniformly sampled pair is also uniform on the player
labels.

For nonnegative quantities, we write \(x\lesssim y\) if \(x\le Cy\)
for a common constant \(C\), and \(x\gtrsim y\) if \(y\lesssim x\).
We write \(x\asymp y\) when both bounds hold. Unless otherwise
indicated, the constants may depend on the fixed parameters
\(K,\beta,\delta,\tau\), on fixed moment orders, and on common
width-condition data where required. They are uniform over \(N,q,t\),
admissible skill arrays, and invariant laws. In particular, the mean
boundary spacing \(\delta\) is fixed and strictly positive.

\subsection{Regularity of the matching law}\label{sec:matching-regularity}
The Poisson bands make the matching probabilities continuous in the rating
vector and give every perfect matching positive probability. We use these
properties at fixed population size to establish existence and uniqueness
of the invariant law and to identify skill differences from stationary
comparisons.

For \(x\in\mathcal H_0\), let \(\mathcal Q_x\) be the law of the perfect
matching produced by the rule in Section~\ref{sec:batches} at rating state
\(x\). We use \(\|\mu-\nu\|_{\mathrm{TV}}=\frac12\sum_M|\mu(M)-\nu(M)|\).

\begin{lemma}[Regularity of the matching law]\label{lem:matching-regularity}
Fix the batch design and \(\delta>0\). For all \(x,y\in\mathcal H_0\)
and every perfect matching \(M\),
\[
\begin{aligned}
 \textup{(i)}\quad \|\mathcal Q_x-\mathcal Q_y\|_{\mathrm{TV}}
 &\le \sum_{i=1}^N(1-e^{-|x_i-y_i|/\delta})
 \le \frac{\sqrt N}{\delta}\|x-y\|_2,\\
 \textup{(ii)}\quad \mathcal Q_x(M)
 &\ge \frac{\exp[-(\max_i x_i-\min_i x_i)/\delta]}{(N-1)!!}>0.
\end{aligned}
\]
\end{lemma}

\begin{proof}
To prove (i), construct the matchings at \(x\) and \(y\) using the same
batch allocation and Poisson boundaries. For each player, draw an
independent uniform variable on \([0,1]\) and use it in both states as
the fractional position of that player's virtual location within their
band. If no boundary lies between \(x_i\) and \(y_i\) for any \(i\),
every player has the same band and virtual location in both constructions,
so the matchings coincide. The number of boundaries between \(x_i\) and
\(y_i\) is Poisson with mean \(|x_i-y_i|/\delta\). The probability of at
least one boundary is therefore \(1-e^{-|x_i-y_i|/\delta}\). The coupling
bound for total variation and a union bound give the first inequality
in (i). The second follows from \(1-e^{-u}\le u\) and Cauchy--Schwarz.

To prove (ii), the probability that no boundary lies between the
smallest and largest ratings is
\(\exp[-(\max_i x_i-\min_i x_i)/\delta]\). On this event, conditional on
the boundaries, all virtual locations are independent and uniform in the
same band, independently of the batch allocation. The conditional
matching law is invariant under relabeling and hence uniform over the
\((N-1)!!\) perfect matchings. This gives the lower bound in (ii).
\end{proof}


\section{Stationary laws and time averages}\label{sec:stationarity}
We establish existence and population-uniform moment bounds for all
positive gains, logistic slopes and mean boundary spacings. We prove uniqueness and convergence of
time averages under the sufficient condition \(K\beta\le4\). The scale estimates in
subsequent sections apply to every invariant law, regardless of uniqueness.

\subsection{Existence and moment control}\label{sec:existence}
To establish existence and bound the moments of invariant laws, we use
a Lyapunov function that grows rapidly as ratings move away from zero.
Its drift is its expected change over one round, conditional on the
current ratings. We seek a drift bound in which the expected decrease
grows with the value of the function when that value is large. This
gives a uniform bound over time on its expectation, which makes the
time-averaged laws tight. The Feller property then ensures that their
weak limits are invariant. The same drift bound also controls moments
under any invariant law.

The negative contribution to the drift comes from games between players
with widely separated ratings. In such a game, the Elo forecast gives
the higher-rated player a win probability close to one, while the true
win probability is bounded away from one. The expected transfer
therefore goes from the higher-rated player to the lower-rated player.
To quantify this effect across the population, we order players by their
actual ratings. After a monotone transformation of the ratings, the gap
between two opponents is the sum of the successive increments at the
cuts they cross. Lemma~\ref{lem:rank-cuts} applies to cuts determined by
arbitrary sets of labels, so it bounds from below the expected number
of games crossing each cut in the actual rating order. Summing the
increments with these crossing counts gives a lower bound on the total
transformed gap, and hence quantifies the negative contribution to the
drift.

Let \(\mathcal P\) be the one-round transition operator on
\(\mathcal H_0\), so that \(\mathcal P f(R)=\E[f(R_{t+1})\mid R_t=R]\)
whenever this expectation is defined. For \(s>0\), set
\[
 M_s(R)=\frac1N\sum_{i=1}^N\cosh(sR_i),
\]
and denote the mean of the \(q\) largest values of \(\cosh(sR_i)\) by
\(M_s^{\mathrm{top}}(R)\). The latter controls the contribution of the
extreme ratings to the drift.

\begin{lemma}[Uniform upper drift]\label{lem:cosh-drift}
For every admissible batch design and skill array, every \(\delta>0\),
and every \(R\in\mathcal H_0\), the following bound holds whenever
\(0<sK\le1\).
\begin{equation}\label{eq:upper-drift}
(\mathcal P-I)M_s\le C_1 s^2 M_s
 -c_1\frac{s}{B}(M_s^{\mathrm{top}}-1),
\end{equation}
where \(c_1=Ka/16\) and \(C_1=K/(2e\beta)+eK^2/2\).
Here \(I\) denotes the identity operator.
\end{lemma}
\begin{proof}
We first bound the drift in one game. We then use the cut bound to
estimate the expected total transformed gap across games and relate
that estimate to the \(q\) largest terms in \(M_s\).

\smallskip
\noindent\textit{Step 1. Drift in one game.}
Fix the state \(R\) and the matching \(M\). Write
\(\sigma_i=\sinh(sR_i)\) for each player. In a game with \(R_i\ge R_j\),
the two players' combined contribution after a transfer \(u\) to player
\(i\) is
\[
 \Phi_{ij}(u)=\cosh(s(R_i+u))+\cosh(s(R_j-u)).
\]
For \(|u|\le K\), we have
\(\Phi_{ij}''(u)=s^2\Phi_{ij}(u)\le es^2\Phi_{ij}(0)\), since
\(\cosh(x+y)\le e^{|y|}\cosh x\) and \(sK\le1\).
As \(|\Delta R_i|\le K\), Taylor's formula gives
\[
 \E[\Phi_{ij}(\Delta R_i)-\Phi_{ij}(0)\mid R,M]
 \le \Phi_{ij}'(0)\,\E[\Delta R_i\mid R,M]
       +\tfrac12 eK^2s^2\Phi_{ij}(0).
\]
The addition formulas give
\[
 \Phi_{ij}'(0)=s(\sigma_i-\sigma_j)
 =s\Phi_{ij}(0)\tanh\!\left(\frac{s(R_i-R_j)}2\right)\ge0.
\]
We can therefore use the upper bound
\(\E[\Delta R_i\mid R,M]=K(p_{ij}-\widehat p_{ij})
 \le K(e^{-\beta(R_i-R_j)}-a)\).
Applying \(\tanh x\le x\) and \(xe^{-\beta x}\le1/(e\beta)\)
for \(x\ge0\) gives
\[
 \E[\Phi_{ij}(\Delta R_i)-\Phi_{ij}(0)\mid R,M]
 \le C_1s^2\Phi_{ij}(0)-Kas(\sigma_i-\sigma_j).
\]

\smallskip
\noindent\textit{Step 2. From cut crossings to the total gap.}
To use Lemma~\ref{lem:rank-cuts}, we compare the total gap across actual
games with a sum that counts each cut increment \(\min(k,N-k,q)\) times.
Taking the difference between the upper and lower \(q\) terms in the
transformed rating order gives exactly these weights. It also retains
the extremes on both sides, which we use in Step~3.

Order players by their actual ratings, breaking ties by label, and
write \(R_{(k)}\) and \(\sigma_{(k)}\) for the corresponding ordered
values. Set
\[
 L_s=\sum_{\ell=1}^{q}
       \bigl(\sigma_{(N+1-\ell)}-\sigma_{(\ell)}\bigr).
\]
Let \(\xi_k=\sigma_{(k+1)}-\sigma_{(k)}\ge0\), and let
\(\widetilde X_k\) count the actual games crossing the cut after rank
\(k\) in this order. If \(\Gamma\) is the sum of the transformed gaps
over the actual games, then
\[
 \Gamma=\sum_{k=1}^{N-1}\widetilde X_k\,\xi_k,
 \qquad
 L_s=\sum_{k=1}^{N-1}\min(k,N-k,q)\,\xi_k.
\]
In the first identity, each game contributes the increments at the
cuts it crosses. In the second, the \(\ell\)th difference contributes
\(\xi_k\) exactly when \(\ell\le k\le N-\ell\).

The cut here is determined by the \(k\) lowest-rated labels, so we use
the arbitrary-label-set bound in Lemma~\ref{lem:rank-cuts}. Given \(R,Z\),
the expected crossing count is at least \(\min(k,N-k,q)/8\).
The cut and its increment are fixed given \(R\). Averaging over \(Z\)
given \(R\) and using the two identities yields
\[
 \E[\Gamma\mid R]\ge L_s/8.
\]

\smallskip
\noindent\textit{Step 3. From the total gap to the largest terms.}
Let \(R_{\mathrm{med}}\) be a median. Since \(q\le N/2\), the upper and
lower \(q\) terms in \(L_s\) give the \(q\) largest transformed distances
from the median in each half of the rating order. Thus, for any set
\(A\) of \(q\) labels,
\[
 \sum_{i\in A}|\sigma_i-\sinh(sR_{\mathrm{med}})|\le L_s.
\]

Centering controls the additional distance from the median to zero.
The gaps \(R_{(N+1-\ell)}-R_{(\ell)}\) are nonincreasing in \(\ell\), so
their mean over the first \(q\) terms is at least their mean over all
\(N/2\) terms. The latter equals
\(2N^{-1}\sum_i |R_i-R_{\mathrm{med}}|\), which is at least
\(2|R_{\mathrm{med}}|\) because the ratings sum to zero. Applying
\(\sinh x-\sinh y\ge2\sinh((x-y)/2)\) for \(x\ge y\) and Jensen's
inequality gives \(L_s\ge2q|\sinh(sR_{\mathrm{med}})|\).
Taking \(A\) to be the labels of the \(q\) largest values of
\(\cosh(sR_i)\), the triangle inequality and
\(\cosh x-1\le|\sinh x|\) give
\[
 q(M_s^{\mathrm{top}}-1)\le
 L_s+q|\sinh(sR_{\mathrm{med}})|\le 2L_s.
\]

Each player appears in exactly one game. Summing the one-game bounds,
averaging over the matching, and dividing by \(N\) therefore gives
\[
\begin{aligned}
 (\mathcal P-I)M_s
 &\le C_1s^2M_s-\frac{Kas}{N}\E[\Gamma\mid R]\\
 &\le C_1s^2M_s-\frac{Kas}{8N}L_s\\
 &\le C_1s^2M_s-\frac{Ka}{16}\frac{s}{B}(M_s^{\mathrm{top}}-1),
\end{aligned}
\]
where \(q/N=1/B\). This proves \eqref{eq:upper-drift}.
\end{proof}

The existence argument below follows the same drift and tightness steps
as Cortez and Tossounian~\cite[Theorem~3.1]{CortezTossounian2026}. In
their sequential model, every pair has a fixed sampling probability,
and their drift estimate uses the pair with the largest and smallest
rating errors. Here the matching law depends on the current ratings.
Lemma~\ref{lem:rank-cuts} controls the combined contribution of games
crossing cuts in the actual rating order, yielding the drift estimate
used below for population-uniform moment bounds on the scale \(B\).

Set \(b_{\max}=\min\{1/K,c_1/(2C_1)\}\), with \(c_1\) and \(C_1\)
as in Lemma~\ref{lem:cosh-drift}. For \(0<b_0\le b_{\max}\), write
\(b=b_0/B\) and \(\kappa=c_1b_0/(2B^2)\).

\begin{theorem}[Existence and upper scale]\label{thm:existence}
For every \(K,\beta,\delta>0\), the following hold.

\textup{(i)} An invariant probability law on \(\mathcal H_0\) exists.

\textup{(ii)} For every invariant law \(\pi\) and every \(0<b_0\le b_{\max}\),
\begin{equation}\label{eq:exponential-moment}
 \E_\pi\!\left[\frac1N\sum_{i=1}^N
          \cosh(b_0 R_i/B)\right]\le2.
\end{equation}

\textup{(iii)} For every fixed \(p>0\) and every invariant law \(\pi\),
\[
 \E_\pi\!\left[\frac1N\sum_{i=1}^N |R_i|^p\right]\lesssim_p B^p.
\]
The implicit constant depends only on \(K,\beta,\tau,p\).
\end{theorem}

\begin{proof}
We derive a geometric drift bound with fixed point \(2\). Its iterate
controls the time-averaged laws from a fixed initial state and gives an
exponential moment bound for every invariant law.

\emph{Geometric drift at scale \(B\).}
Fix \(0<b_0\le b_{\max}\). Since \(b_0\le1/K\), we have \(bK\le1\),
so we may apply Lemma~\ref{lem:cosh-drift} with \(s=b\). The same
restriction gives \(0<\kappa\le a/(32B^2)<1\). The restriction
\(b_0\le c_1/(2C_1)\) gives \(C_1b^2\le\kappa\). Using
\(M_b^{\mathrm{top}}\ge M_b\) and \(c_1b/B=2\kappa\), we obtain
\[
 (\mathcal P-I)M_b
 \le\kappa M_b-2\kappa(M_b-1)=-\kappa M_b+2\kappa .
\]
Hence
\begin{equation}\label{eq:geometric-drift}
 \mathcal P M_b\le(1-\kappa)M_b+2\kappa .
\end{equation}
Subtracting \(2\) and iterating yields, for every \(x\in\mathcal H_0\)
and every integer \(t\ge0\),
\begin{equation}\label{eq:iterated-drift}
 \mathcal P^t M_b(x)\le 2+(1-\kappa)^t(M_b(x)-2)
 \le\max\{2,M_b(x)\}.
\end{equation}
In particular, \(M_b(0)=1\), so the expectation from zero is at most
\(2\) at every time.

\emph{Existence.}
Fix an initial state \(x\), and let \(\mu_t\) be the average of the laws
at times \(0,\ldots,t-1\). By \eqref{eq:iterated-drift}, the integrals
of \(M_b\) against the Ces\`aro laws \(\mu_t\) are uniformly bounded.
Since \(M_b(y)\ge N^{-1}\cosh(b\max_i|y_i|)\) and \(M_b\) is continuous,
its sublevel sets are compact in \(\mathcal H_0\). Markov's inequality
therefore gives tightness.

By Lemma~\ref{lem:matching-regularity}(i), the matching probabilities
are continuous in the rating state. Given a matching, the outcome
probabilities depend only on skills, and each fixed-outcome update is
continuous in the ratings. Since there are finitely many matchings
and outcomes, \(\mathcal P f\) is a finite sum of bounded continuous
functions for every bounded continuous \(f\). Thus \(\mathcal P\)
is Feller. For such an \(f\),
\[
 \int(\mathcal P f-f)\,d\mu_t
 =\frac{\mathcal P^t f(x)-f(x)}{t}\longrightarrow0 .
\]
Passing to a weakly convergent subsequence shows that its limit is
invariant. This is the Krylov--Bogolyubov argument.

\emph{Exponential moments under any invariant law.}
Fix an invariant law \(\pi\). To apply invariance before establishing
integrability of \(M_b\), take \(H\ge2\) and use \(M_b\wedge H\).
Invariance gives
\(\E_\pi[M_b\wedge H]=\E_\pi[\mathcal P^t(M_b\wedge H)]\).
By positivity of \(\mathcal P^t\) and \eqref{eq:iterated-drift},
\[
 \mathcal P^t(M_b\wedge H)
 \le H\wedge\mathcal P^t M_b
 \le H\wedge\{2+(1-\kappa)^t(M_b-2)\}.
\]
The right-hand side is bounded by \(H\) and tends pointwise to \(2\).
Bounded convergence gives \(\E_\pi[M_b\wedge H]\le2\).
Letting \(H\to\infty\) gives \eqref{eq:exponential-moment} by monotone
convergence.

\emph{Polynomial moments.}
The ratio \(|z|^p/\cosh(b_{\max}z)\) is bounded on \(\R\).
Evaluate this bound at \(z=R_i/B\), average over the players, and
apply \eqref{eq:exponential-moment} with \(b_0=b_{\max}\).
\end{proof}

\subsection{Uniqueness and time averages}\label{sec:uniqueness}
We now study uniqueness of the invariant law and convergence of time
averages from every fixed initial state. To compare two starting states,
we run the chain from one state and replay its matches and outcomes from
the other. When \(K\beta\le4\), the Euclidean distance between the two
rating vectors cannot increase under these common updates, because the
logistic forecast has maximal slope \(\beta/4\).

This is where rating-based matching matters. The same matching can have
different probabilities at the two rating vectors, and the replay uses
matches drawn at the first chain's ratings. However, Lemma~\ref{lem:matching-regularity}(i) controls
the difference between the two matching laws, and we will show that the
distances between the two rating vectors are summable. Together, these
properties allow us to transfer almost-sure properties of a genuine
chain to the replay. We use this construction together with the asymptotic coupling criterion
of Hairer, Mattingly and Scheutzow~\cite[Corollary~2.2]{HairerMattinglyScheutzow2011}
to establish uniqueness, and then extend the convergence of ergodic
averages to arbitrary initial states.

\begin{theorem}[Uniqueness and Cesàro convergence]\label{thm:uniqueness}
If \(0<K\beta\le4\), the invariant law \(\pi\) on
\(\mathcal H_0\) is unique. For a chain \(X\) started from any fixed
\(x\in\mathcal H_0\) and every integer \(t\ge1\), let
\[
 \widehat\mu_t=\frac1t\sum_{k=0}^{t-1}\delta_{X_k},
 \qquad
 \mu_t=\E_x[\widehat\mu_t]
\]
denote its empirical and expected Ces\`aro laws, respectively,
where \(\delta_z\) denotes the point mass at \(z\).

Almost surely, \(\widehat\mu_t\) converges weakly to \(\pi\), and
\[
 \int f\,d\widehat\mu_t\longrightarrow\int f\,d\pi
\]
for every continuous function \(f\) of polynomial growth.
Both convergences also hold for \(\mu_t\).
\end{theorem}

We establish uniqueness by applying the following special case of the
asymptotic coupling criterion of Hairer, Mattingly and
Scheutzow~\cite[Corollary~2.2]{HairerMattinglyScheutzow2011}.

\smallskip
\noindent\textbf{Asymptotic coupling criterion (Hairer, Mattingly and
Scheutzow).}
\textit{Consider a Markov chain on a Polish metric space \((E,d)\),
and denote its path law starting from \(z\in E\) by \(\mathbb P_z\).
Suppose that for each \(x,y\in E\) there exists a joint law of two paths,
depending measurably on \((x,y)\), with the following properties:}

\textup{(i)} \textit{The marginal path laws are absolutely continuous with
respect to \(\mathbb P_x\) and \(\mathbb P_y\), respectively.}

\textup{(ii)} \textit{With positive probability, the distance between the
states on the two paths at time \(t\) tends to zero as \(t\to\infty\).}

\textit{Then the chain has at most one invariant probability measure.}
\smallskip

In our setting, the following lemma provides the two ingredients needed
to apply this criterion, together with estimates that will allow us to
transfer time averages between starting states.

\begin{lemma}[Replay from another initial state]\label{lem:replay}
Assume \(0<K\beta\le4\), and let \(x,y\in\mathcal H_0\). Let
\(X\) be the chain started from \(x\), with matching \(M_t\) and outcomes
\(W_{ij,t}\) in round \(t\). Define the replay \(Y\) by \(Y_0=y\) and
\[
 Y_{i,t+1}=Y_{i,t}
 +K\bigl(W_{ij,t}-p_\beta(Y_{i,t}-Y_{j,t})\bigr),
 \qquad j=M_t(i).
\]
Write \(d_t=\|X_t-Y_t\|_2\), and denote by \(\mathbb P_z\) the path law
of the chain started from \(z\in\mathcal H_0\). Then:

\textup{(i)} Almost surely, \(d_{t+1}\le d_t\) for every \(t\ge0\).
Moreover,
\[
 \E\!\left[\sum_{t=0}^{\infty}d_t\right]<\infty .
\]

\textup{(ii)} The path law of \(Y\) is absolutely continuous with respect
to the path law \(\mathbb P_y\).
\end{lemma}

The proof is given in Appendix~\ref{app:stability-uniqueness}.

\begin{proof}[Proof of Theorem~\ref{thm:uniqueness}]
We first establish uniqueness using Lemma~\ref{lem:replay}. We then transfer the
ergodic averages under the invariant law to chains started from arbitrary
initial states.

\smallskip
\noindent\textit{Step 1. Uniqueness.}\par\nopagebreak[4]
The centered state space \(\mathcal H_0\), equipped with the Euclidean
metric, is Polish. For any \(x,y\in\mathcal H_0\), let \(X\) and \(Y\)
be the trajectories constructed in Lemma~\ref{lem:replay}.

Since \(X\) is a genuine chain and \(Y\) satisfies
Lemma~\ref{lem:replay}(ii), their joint law satisfies condition (i) of
the criterion. Moreover, Lemma~\ref{lem:replay}(i) gives
\[
 \|X_t-Y_t\|_2\longrightarrow0
 \qquad\text{almost surely},
\]
so condition (ii) is also satisfied.

The joint path law depends measurably on \(x\) and \(y\). Indeed, the
probabilities of finite sequences of matchings and outcomes are
continuous in the initial states, as are the corresponding rating
trajectories. Thus the probabilities of cylinder events are
measurable.

The asymptotic coupling criterion therefore gives uniqueness of the
invariant law, whose existence was established in
Theorem~\ref{thm:existence}.

\smallskip
\noindent\textit{Step 2. Transfer of time averages to arbitrary initial states.}\par\nopagebreak[4]
Take \(b_0=b_{\max}\) and the corresponding \(b\). Choose a countable
uniformly dense subset of \(C_0(\mathcal H_0)\), the continuous functions
vanishing at infinity.

Since the unique invariant law \(\pi\) is ergodic and \(M_b\) is
\(\pi\)-integrable by \eqref{eq:exponential-moment}, apply Birkhoff's
theorem to the chain started under \(\pi\) and condition on its initial state.
For \(\pi\)-almost every initial state \(y\), along the chain \(R\)
started from \(y\), almost surely,
\[
 \frac1t\sum_{k<t}f(R_k)\longrightarrow\int f\,d\pi
\]
simultaneously for all functions \(f\) in the dense set, and the averages
of \(M_b(R_k)\) converge to a finite limit. Fix such a state \(y\).

Now fix any \(x\in\mathcal H_0\), and let \(X\) and \(Y\) be as in
Lemma~\ref{lem:replay}. By part (ii) of the lemma, the same almost-sure properties
hold along the replay \(Y\). Since each function in the dense set is
uniformly continuous and \(d_t\to0\), the averages along \(X\) have the
same limits.

Moreover, \(d_t\le d_0\) and \(\cosh(u+v)\le e^{|v|}\cosh u\) give
\[
 M_b(X_t)\le e^{bd_0}M_b(Y_t).
\]
Consequently, almost surely,
\begin{equation}\label{eq:transferred-averages}
\begin{gathered}
 \frac1t\sum_{k<t}f(X_k)\longrightarrow\int f\,d\pi
 \qquad\text{for all }f\text{ in the dense set},\\
 \sup_{t\ge1}\frac1t\sum_{k<t}M_b(X_k)<\infty .
\end{gathered}
\end{equation}

\smallskip
\noindent\textit{Step 3. Convergence of empirical and expected Ces\`aro laws.}\par\nopagebreak[4]
Work on the probability-one event in \eqref{eq:transferred-averages}. Since \(M_b\) has compact
sublevel sets and
\[
 \sup_{t\ge1}\int M_b\,d\widehat\mu_t<\infty,
\]
the empirical laws \(\widehat\mu_t\) are tight. The limits of the bounded
tests in \eqref{eq:transferred-averages} identify every weak limit as \(\pi\). Hence
\(\widehat\mu_t\) converges weakly to \(\pi\).

At fixed \(N\), every continuous function \(f\) of polynomial growth
satisfies \(|f|=o(M_b)\) at infinity. Using continuous cutoffs, the
uniform bound on the empirical integrals of \(M_b\), and
\(\int M_b\,d\pi\le2\), we obtain
\[
 \int f\,d\widehat\mu_t\longrightarrow\int f\,d\pi.
\]
The argument applies to every such function on the same probability-one
event.

Finally, \(f^2\le C_fM_b\) for a constant \(C_f\). Jensen's inequality
and \eqref{eq:iterated-drift} give
\[
 \sup_{t\ge1}\E_x
 \left[\left(\int f\,d\widehat\mu_t\right)^2\right]
 \le C_f\max\{2,M_b(x)\}.
\]
Uniform integrability therefore yields
\[
 \int f\,d\mu_t
 =\E_x\!\left[\int f\,d\widehat\mu_t\right]
 \longrightarrow\int f\,d\pi.
\]
Taking bounded continuous \(f\) also gives weak convergence of
\(\mu_t\).
\end{proof}


\section{Stationary scale and its formation}\label{sec:scale}
We now study how the scale of rating dispersion depends on the mean
batch size \(B\). We derive population-uniform estimates of the variance
both at stationarity and at each time when all ratings start from zero.
We then compare the rating gaps between actual opponents with those
between uniformly sampled players.

\subsection{Width conditions and scale theorems}\label{sec:width}
Theorem~\ref{thm:existence} gives an upper bound of order \(B^2\) for
the stationary variance. The exponential drift estimate in
Lemma~\ref{lem:cosh-drift} also yields an upper bound of order
\(\min(t,B^2)\) from zero. We seek matching lower bounds in both cases,
using a common one-round drift estimate.

Consider the change in half the sum of the squared ratings in a game
between \(i\) and \(j\). Since \(\Delta R_j=-\Delta R_i\), the change is
\[
 (R_i-R_j)\Delta R_i+(\Delta R_i)^2.
\]
Conditional on the ratings and the matching, the squared-update term
has expectation at least \(K^2a(1-a)\), while the mean transfer of
points may reduce the potential. The latter depends on actual
rating differences, whereas the matching rule controls gaps between
virtual locations. By Lemma~\ref{lem:virtual-displacement}, the root
mean square virtual displacement is \(\delta\), regardless of batch size.
We impose a width condition that leaves a positive margin after
accounting for this displacement cost, and use the geometry of the
batches to control the remaining cost of gaps between paired
virtual locations.

We give two explicit sufficient width tests. Write \(L_\beta=\beta/4\)
and \(C_L=L_\beta(1-KL_\beta+K^2L_\beta^2)\).
\begin{align}
 \delta&\le K\sqrt{a(1-a)},\tag{D}\label{eq:width-D}\\
 \delta^2&\le\frac{K}{16C_L}.\tag{N}\label{eq:width-N}
\end{align}
The threshold in \eqref{eq:width-D} is the smallest possible conditional
standard deviation of a rating update over the admissible skill
range. Test~\eqref{eq:width-N} exploits the logistic form of the
win probability and has a threshold independent of the skill bound
\(\tau\). For fixed \(\beta,\tau\), the two thresholds on \(\delta\)
have orders \(K\) and \(\sqrt K\) as \(K\downarrow0\).

To treat the two tests within a common argument, we allow a
skill-dependent linear correction to the quadratic rating potential.
For \(\ell\in\{0,1\}\), \(b_*>0\), a rating difference \(x\), and a
skill difference \(y\), define
\begin{equation}\label{eq:width-function}
\begin{split}
 U_\ell(x,y)={}&(x+\ell y)(p_\beta(x)-p_\beta(y))\\
 &-K\{p_\beta(y)(1-p_\beta(y))
          +(p_\beta(x)-p_\beta(y))^2-b_*\}.
\end{split}
\end{equation}
In a game between \(i\) and \(j\), the conditional expected change in
half the sum of \((R_i+\ell\theta_i)^2\) and
\((R_j+\ell\theta_j)^2\) is
\[
 K[Kb_*-U_\ell(R_i-R_j,\theta_i-\theta_j)].
\]
The case \(\ell=0\) gives the uncorrected quadratic potential.
At equal ratings the conditional mean square of one update is
\(K^2/4\) for every skill difference, suggesting \(b_*=1/4\).
For this choice, \(U_0(0,y)=0\), so a quadratic upper envelope
would require a zero slope there. Its slope
\((1/2-p_\beta(y))(1-2KL_\beta)\) is generally nonzero.
With \(\ell=1\), the correction gives
\(U_1(0,y)=-y(p_\beta(y)-1/2)\le0\). The logistic structure
then permits the bound \(U_1(x,y)\le C_Lx^2\) uniformly over
skill differences.

\medskip
\noindent\textbf{Width condition.}
There exist \(\ell\in\{0,1\}\), \(b_*>0\), and a convex, nondecreasing
function \(\Psi:[0,\infty)\to[0,\infty)\) satisfying
\begin{equation}\tag{W}\label{eq:width-W}
 \begin{gathered}
 \Psi(0)=0,\qquad U_\ell(x,y)\le\Psi(|x|)
      \quad(x\in\R,\ |y|\le2\tau),\\
 g_W=Kb_*-\E\Psi(2T)>0,
 \end{gathered}
\end{equation}
where \(T\) is from Lemma~\ref{lem:virtual-displacement}.
The choices and the positive margin \(g_W\) are common over the
population family and independent of \(N,q\), the skill array, and
the state.

The first requirement in \eqref{eq:width-W} bounds the expected
one-game change in the corrected quadratic potential, divided
by \(K\), from below by the fixed gain \(Kb_*\) minus a penalty
that depends on the rating gap alone. The absolute difference
between the actual and virtual gaps is at most
\(|Z_i-R_i|+|Z_j-R_j|\). By convexity, the penalty at this sum
is bounded by the mean of \(\Psi(2|Z_i-R_i|)\) and
\(\Psi(2|Z_j-R_j|)\).
The second requirement ensures that the gain exceeds the expected
displacement penalty in this bound. The margin \(g_W\) leaves room
for the cost of gaps between paired virtual locations.

\medskip
\noindent\textbf{Sufficient tests and slope bound.}
\textit{The following slope bound holds for all \(x\in\R\),
\(|y|\le2\tau\), \(\ell\in\{0,1\}\), and \(b_*>0\):}
\begin{equation}\tag{S}\label{eq:width-slope}
 |\partial_x U_\ell(x,y)|\le C_U
 :=1-a+\frac1e+(2\tau+2K(1-a))\frac{\beta}{4}.
\end{equation}
\textit{Test~\eqref{eq:width-D} implies \eqref{eq:width-W}
with \(\ell=0\), \(b_*=a(1-a)\). Test~\eqref{eq:width-N}
implies \eqref{eq:width-W} with \(\ell=1\), \(b_*=1/4\).
Both include equality.}
\medskip

The proof, including the construction of the envelopes \(\Psi\), is
given in Appendix~\ref{app:width}. The next two theorems use
\eqref{eq:width-W} only for the lower bounds. All comparisons use
the uniformity convention in Section~\ref{sec:measures}.

\begin{theorem}[Stationary scale]\label{thm:stationary-scale}
For every positive \(\delta\), every invariant law \(\pi\), and every
fixed \(p>0\),
\[
 \E_\pi\!\left[\frac1N\sum_{i=1}^N |R_i|^p\right]\lesssim_p B^p .
\]
In particular, \(V_N\lesssim B^2\). If \eqref{eq:width-W} holds
(in particular, whenever either \eqref{eq:width-D} or
\eqref{eq:width-N} holds), the moment bounds hold with \(\asymp_p\) in place of
\(\lesssim_p\), and
\begin{equation}\label{eq:stationary-scale}
 V_N\asymp B^2\asymp (1-\rho_{\mathrm{rank}})^{-1}.
\end{equation}
\end{theorem}

\begin{theorem}[Formation of the scale from zero]\label{thm:zero-start-scale}
Start from \(R_{i,0}=0\) for every \(i\). For every positive \(\delta\)
and fixed \(p>0\), the following bounds hold uniformly over
integers \(t\ge1\):
\[
 \E\!\left[\frac1N\sum_{i=1}^N |R_{i,t}|^p\right]
      \lesssim_p \min(\sqrt t,B)^p .
\]
In particular, \(V_N(t)\lesssim\min(t,B^2)\).
If \eqref{eq:width-W} holds (in particular, under either
\eqref{eq:width-D} or \eqref{eq:width-N}), the moment bounds hold with \(\asymp_p\) in place of
\(\lesssim_p\), and
\begin{equation}\label{eq:transient-scale}
 V_N(t)\asymp\min(t,B^2).
\end{equation}
\end{theorem}

Both theorems hold with or without uniqueness of the invariant law.
Under the width condition, as \(B\) grows, the virtual rank
correlation approaches one and the stationary variance is of order
\(B^2\), even though skills stay bounded. The zero-start variance has
order \(t\) up to \(B^2\) and order \(B^2\) thereafter. Thus \(B^2\)
is the time scale for the formation of dispersion; the estimate
concerns the order of the variance at each time. A single one-round
lower bound yields both theorems.

\subsection{A common lower drift}\label{sec:lower-drift}
For a matched pair \(i,j\), define the normalized conditional second
moment of an update
\begin{equation}\label{eq:Qij}
\begin{split}
 Q_{ij}
 &=p_{ij}(1-p_{ij})+(\widehat p_{ij}-p_{ij})^2\\
 &=K^{-2}\E[(\Delta R_i)^2\mid R,M,i,j],
\end{split}
\end{equation}
where the conditioning fixes a matched pair before the outcomes.
The bounds
\(a(1-a)\le Q_{ij}\le1-a\) follow from the variance term
and from
\[
 Q_{ij}=p_{ij}(1-\widehat p_{ij})^2+(1-p_{ij})\widehat p_{ij}^{2}.
\]
Indeed the right side, as a convex function of the forecast in
\([0,1]\), is bounded by \(\max(p_{ij},1-p_{ij})\le1-a\).
The same two bounds hold for any forecast in \([0,1]\)
and any win probability in \([a,1-a]\).

The sum of paired virtual gaps in a batch is bounded by the range
of its virtual locations, which need not be uniformly bounded.
To control this cost, for \(h\ge K\) we clip the derivative of the
quadratic potential to the window \([-h,h]\):
\[
 f_h(x)=(-h)\vee(x\wedge h),\qquad H_h(x)=\int_0^x f_h(u)\,du.
\]
The intervals between paired clipped virtual locations have total
length at most \(2h\) per batch. The quadratic gain is retained for
games whose ratings and updates stay in the window, while games
near or beyond its boundary require a separate estimate.
Define
\begin{align*}
 W_h(R)&=\frac1N\sum_{i=1}^N
          [H_h(R_i)+\ell\theta_i f_h(R_i)]+\tau h,\\
 m_h(R)&=\frac1N\sum_{i=1}^N\mathbf1_{\{|R_i|>h-K\}} ,
\end{align*}
where \(\ell\) is from \eqref{eq:width-W}. The constant \(\tau h\)
makes the potential nonnegative, and \(m_h(R)\) is the fraction of
players near or beyond the boundary of the window.

\begin{lemma}[Uniform lower drift]\label{lem:lower-drift}
Assume \eqref{eq:width-W}. For every state and \(h\ge K\),
\begin{equation}\label{eq:lower-drift}
\begin{aligned}
 (\mathcal P-I)W_h(R)&\ge \frac{Kg_W}{2}
       -KC_\partial m_h(R)-2KC_U\frac{h}{B}\\
 &\ge c_0-C_0m_h(R)-C_0\frac{h}{B},
\end{aligned}
\end{equation}
where \(C_U\) is from \eqref{eq:width-slope} and
\[
 C_\partial=3K(1-a)+4\ell\tau+\frac{1}{e\beta},\qquad
 c_0=Kg_W/2,\quad C_0=K\max(C_\partial,2C_U).
\]
\end{lemma}

The three terms represent the gain remaining after accounting
for virtual displacement, the boundary cost, and the cost of the
gaps between paired virtual locations.

\begin{proof}
Fix \(R\), the virtual locations \(Z\) from Section~\ref{sec:batches},
and the matching \(M\) before drawing outcomes. Orient each game
\(\{i,j\}\) so that \(R_i\ge R_j\) and let \(\Delta_{ij}\) be the
conditional expected change in the two players' summands of
\(NW_h\), divided by \(K\). We have
\[
 (\mathcal P-I)W_h(R)
 =\frac KN\E\!\left[\sum_{\{i,j\}\in M}\Delta_{ij}\,\middle|\,R\right].
\]
Call a game \emph{interior} if both ratings have absolute value at
most \(h-K\), and a \emph{boundary game} otherwise. We first obtain
a common bound for these two types of games, then control the
displacement and sum over all games.

\smallskip
\noindent\textit{Step 1. Interior games.}\par\nopagebreak[4]
Both ratings stay in \([-h,h]\) after the update, where
\(H_h(x)=x^2/2\) and \(f_h(x)=x\). Since \(\Delta R_j=-\Delta R_i\),
the change in the two summands is
\[
 [R_i-R_j+\ell(\theta_i-\theta_j)]\Delta R_i+(\Delta R_i)^2.
\]
By \eqref{eq:Qij},
\[
\begin{aligned}
 \Delta_{ij}
 &=KQ_{ij}-[R_i-R_j+\ell(\theta_i-\theta_j)](\widehat p_{ij}-p_{ij})\\
 &=Kb_*-U_\ell(R_i-R_j,\theta_i-\theta_j).
\end{aligned}
\]

\smallskip
\noindent\textit{Step 2. Boundary games.}\par\nopagebreak[4]
Write \(r=f_h(R_i)-f_h(R_j)\ge0\) for the clipped rating gap
in the game under consideration. Convexity of \(H_h\) bounds
the change in the two \(H_h\) terms below by \(r\Delta R_i\).
Since \(f_h\) is 1-Lipschitz, the change in the sum of the two
skill terms is bounded below by \(-2\ell\tau K\). It follows that
\[
 \Delta_{ij}\ge r(p_{ij}-\widehat p_{ij})-2\ell\tau
 \ge -(1-a)r-2\ell\tau.
\]

To apply the same displacement estimate to interior and boundary
games, we compare the boundary penalty \((1-a)r+2\ell\tau\)
with \(U_\ell(r,-2\tau)\).
At the comparison skill difference \(-2\tau\), the win
probability equals \(a\), yielding the linear term \((1-a)r\).
For every \(r\ge0\),
\begin{equation}\label{eq:envelope-growth}
\begin{aligned}
 U_\ell(r,-2\tau)
 &\ge (1-a)r+Kb_*-\{1/(e\beta)+(2\ell\tau+K)(1-a)\}\\
 &\ge (1-a)r+Kb_*-C_\partial+2\ell\tau .
\end{aligned}
\end{equation}
Indeed \(p_\beta(-2\tau)=a\), \(r(1-p_\beta(r))\le1/(e\beta)\),
and the normalized second moment in \eqref{eq:width-function}
is at most \(1-a\).

Combining \eqref{eq:envelope-growth} with Step 1, for every game
with clipped rating gap \(r=f_h(R_i)-f_h(R_j)\),
\[
 \Delta_{ij}\ge Kb_*-U_\ell(r,y)
      -C_\partial\mathbf1_{\{\max(|R_i|,|R_j|)>h-K\}} ,
\]
where \(y=\theta_i-\theta_j\) for an interior game and
\(y=-2\tau\) for a boundary game. In both cases \(|y|\le2\tau\).
The comparison value for a boundary game is used only in this bound.

\smallskip
\noindent\textit{Step 3. From rating gaps to virtual gaps.}\par\nopagebreak[4]
Put \(T_i=|Z_i-R_i|\) and
\(\zeta=f_h(Z_i)-f_h(Z_j)\) for the signed clipped virtual gap.
The Lipschitz property gives \(|r-\zeta|\le T_i+T_j\).
Using \eqref{eq:width-slope}, then \eqref{eq:width-W},
monotonicity and convexity,
\[
\begin{aligned}
 U_\ell(r,y)
 &\le U_\ell(r-\zeta,y)+C_U|\zeta|\\
 &\le \Psi(T_i+T_j)+C_U|\zeta|\\
 &\le \tfrac12[\Psi(2T_i)+\Psi(2T_j)]+C_U|\zeta| .
\end{aligned}
\]

\smallskip
\noindent\textit{Step 4. Summation over games.}\par\nopagebreak[4]
There are \(N/2\) games, each displacement occurs once, and at
most \(Nm_h(R)\) games are boundary games. Within a batch, the
intervals between the paired ordered values of \(f_h(Z_i)\)
have disjoint interiors in \([-h,h]\). Their total length over
all batches is at most \(2qh\). Thus
\[
 \sum_{\{i,j\}\in M}\Delta_{ij}
 \ge\frac N2Kb_*-\frac12\sum_{i=1}^N\Psi(2T_i)
      -2C_Uqh-C_\partial Nm_h(R).
\]
By Lemma~\ref{lem:virtual-displacement}, each displacement given
\(R\) has the law of \(T\). Taking the expectation given \(R\)
and multiplying by \(K/N\) yields
\[
 (\mathcal P-I)W_h(R)\ge \frac{Kg_W}{2}
       -2KC_U\frac{h}{B}-KC_\partial m_h(R),
\]
which proves \eqref{eq:lower-drift}.
\end{proof}

\begin{samepage}
\medskip
\noindent\textit{From the lower drift to the scale bounds.}\par
In stationarity the mean drift vanishes. For sufficiently large
\(B\), choosing \(h\) as a small multiple of \(B\) therefore forces
the expected mass outside the interior window to be bounded below. From zero
ratings, the same drift inequality bounds the expected growth of
\(W_h\) over \(t\) rounds. With \(h\) proportional to
\(\min(\sqrt t,B)\), we obtain a lower bound on the first absolute
moment and use the upper scale bound to control all positive
moments from below. In both proofs let \(i\) be a uniform label
independent of the state. Its absolute rating moments are the
expected population moments.
\end{samepage}

Two observations apply to both proofs. First, the potential satisfies
\begin{equation}\label{eq:window-growth}
 0\le\frac1N\sum_{i=1}^N H_h(R_i)
 \le W_h(R)\le\frac{h}{N}\sum_{i=1}^N|R_i|+2\tau h .
\end{equation}
Indeed \(H_h\ge0\), \(H_h(x)\le h|x|\) and
\(|\ell\theta_i f_h(R_i)|\le\tau h\). Also
\(H_h(x)\ge h^2/8\) for \(|x|\ge h/2\), by its
quadratic form on the window and monotonicity in \(|x|\).

Second, conditional on any state and matching, a player's
two possible post-update ratings differ by exactly \(K\).
At least one has absolute value at least \(K/2\), and each
outcome has conditional probability at least \(a\).
Consequently
\begin{equation}\label{eq:scale-floor}
 \mathbb P(|R_{i,t}|\ge K/2)\ge a,\quad t\ge1,
\end{equation}
for any initial distribution. The bound also holds for a stationary
rating \(R_i\) by invariance. This deals with
bounded values of the target scale, for which the window
argument need not provide a positive estimate.

\begin{proof}[Proof of Theorem~\ref{thm:stationary-scale}]
Fix any invariant law \(\pi\). Theorem~\ref{thm:existence} gives
the moment upper bounds without \eqref{eq:width-W} and, by
\eqref{eq:window-growth}, makes each \(W_h\) integrable.

Assume \eqref{eq:width-W}. By invariance,
\[
 \E_\pi[(\mathcal P-I)W_h]=0.
\]
Taking the expectation in \eqref{eq:lower-drift} bounds the mass
outside the inner window.
\[
 \mathbb P(|R_i|>h-K)=\E_\pi m_h(R)
 \ge \frac{c_0}{C_0}-\frac hB,\qquad h\ge K .
\]
Set \(\alpha=c_0/(2C_0)\). If \(\alpha B\ge3K/2\), take \(h=\alpha B\).
Then \(h-K\ge h/3\), so \(\mathbb P(|R_i|>\alpha B/3)\ge\alpha\).
Otherwise \(\alpha B/3<K/2\), and \eqref{eq:scale-floor} gives
\(\mathbb P(|R_i|>\alpha B/3)\ge a\) from the last update alone.
Thus for every \(p>0\),
\[
 \E|R_i|^p\ge(\alpha B/3)^p\min\{a,\alpha\}.
\]
At \(p=2\), we have \(V_N=\E R_i^2\), and
Proposition~\ref{cor:rank-correlation} gives \eqref{eq:stationary-scale}.
\end{proof}

\begin{proof}[Proof of Theorem~\ref{thm:zero-start-scale}]
\emph{Upper bounds.}
Take \(t\ge1\) and \(b_0=b_{\max}\).
A single exponential moment at the desired scale suffices.
At \(s=b_0/\sqrt t\) we have \(sK\le1\). Dropping the nonpositive
term in \eqref{eq:upper-drift} and iterating from \(M_s(R_0)=1\) gives
\(\E M_s(R_t)\le(1+C_1s^2)^t\le e^{C_1b_0^2}<2\),
since \(C_1b_0^2\le c_1b_0/2\le a/32\).
At \(s=b_0/B\), \eqref{eq:iterated-drift} gives the bound \(2\)
at every time. Taking the larger exponent yields
\[
 \E\cosh\!\left(\frac{b_0 R_{i,t}}{\min(\sqrt t,B)}\right)\le2 .
\]
This gives all the upper bounds without \eqref{eq:width-W},
since \(|x|^p/\cosh(b_0x)\) is bounded for every \(p>0\).

\emph{Lower bounds.}
Assume \eqref{eq:width-W}. Keep \(h=\alpha\min(\sqrt t,B)\) fixed
throughout the first \(t\) rounds, with \(\alpha>0\) as in the
stationary proof. Then \(C_0h/B\le c_0/2\) and \(h^2\le\alpha^2t\).

First suppose \(h\ge2K\) and \(h^2\ge8C_0\).

\smallskip
\noindent\textit{Step 1. Growth of the potential.}\par\nopagebreak[4]
Each player counted by \(m_h\) contributes at least \(h^2/8\)
to the sum of the \(H_h\)'s, since \(h-K\ge h/2\).
Thus \(m_h\le8W_h/h^2\) by \eqref{eq:window-growth}.
Set \(w_k=\E W_h(R_k)\) for \(0\le k\le t\). For \(0\le k<t\),
Lemma~\ref{lem:lower-drift} gives
\[
 w_{k+1}\ge(1-8C_0/h^2)w_k+c_0/2,\qquad w_0=\tau h.
\]
In this lower bound each round adds \(c_0/2\) and retains a
nonnegative fraction \(1-8C_0/h^2\) of the previous value.
Iteration and \(t/h^2\ge1/\alpha^2\) give
\[
 \frac{w_t}{h^2}\ge
 \frac{c_0}{16C_0}\{1-(1-8C_0/h^2)^t\}
 \ge\frac{c_0}{16C_0}(1-e^{-8C_0/\alpha^2})=:c_2>0 .
\]
\smallskip
\noindent\textit{Step 2. From the potential to the first moment.}\par\nopagebreak[4]
The last update gives \(\E|R_{i,t}|\ge aK/2\) by
\eqref{eq:scale-floor}. Hence \eqref{eq:window-growth} yields
\(c_2h\le\E|R_{i,t}|+2\tau\lesssim\E|R_{i,t}|\).
If either size restriction fails, \(h\) is bounded and the last
update alone gives the same comparison \(h\lesssim\E|R_{i,t}|\).

\smallskip
\noindent\textit{Step 3. From the first moment to all positive moments.}\par\nopagebreak[4]
In both cases, by Paley--Zygmund and the second-moment upper bound,
\[
 \mathbb P\!\left(|R_{i,t}|\ge\tfrac12\E|R_{i,t}|\right)
 \ge \frac{(\E|R_{i,t}|)^2}{4V_N(t)}\gtrsim1 .
\]
On this event \(|R_{i,t}|\gtrsim\min(\sqrt t,B)\), which gives
the lower bound for every \(p>0\), including \(0<p<1\).
Taking \(p=2\) proves \eqref{eq:transient-scale}.
\end{proof}

\subsection{Actual and uniformly sampled opponents}\label{sec:gaps}
The population spread need not be typical of the games actually played.
We compare the mean absolute rating gap on played games with that for
uniformly sampled distinct players, in stationarity and from zero.
Two stationary identities will also explain the prediction results in
Section~\ref{sec:implications}. Only the first is needed here to
control absolute opponent gaps.

\begin{lemma}[Stationary balances]\label{lem:stationary-balances}
Under every invariant law and for every fixed label vector \(f=(f_i)_{i=1}^N\),
\begin{align}
 \E_M[(R_i-R_j)(\widehat p_{ij}-p_{ij})]&=K\E_M Q_{ij},
 \label{eq:balance-square}\\
 \E_M[(f_i-f_j)(\widehat p_{ij}-p_{ij})]&=0.
 \label{eq:balance-label}
\end{align}
\end{lemma}
\begin{proof}
We obtain both balances from the squared distance to a fixed vector.
For fixed \(f\), half the squared distance
\(\tfrac12\sum_k(R_k-f_k)^2\) is integrable by
Theorem~\ref{thm:existence}, so its mean change in stationarity is zero.
Since \(\Delta R_j=-\Delta R_i\), each game contributes
\[
 [(R_i-R_j)-(f_i-f_j)]\Delta R_i+(\Delta R_i)^2
\]
to the change. This is symmetric in the two endpoints, so \(2/N\)
times the sum over games is the mean over oriented games.
Condition first on \(R,M\) and the selected game. Using
\(\E[\Delta R_i\mid R,M,i,j]=K(p_{ij}-\widehat p_{ij})\)
and \eqref{eq:Qij}, then averaging and dividing by \(K\), gives
\[
 \E_M\!\left[\big\{(R_i-R_j)-(f_i-f_j)\big\}
         (\widehat p_{ij}-p_{ij})\right]=K\E_M Q_{ij}.
\]
The case \(f=0\) gives \eqref{eq:balance-square}. Subtracting the
general identity from this case gives \eqref{eq:balance-label}.
Both balances concern the actual opponent \(j=M(i)\).
\end{proof}

Define \(A_M=\E_M|R_i-R_j|\) and \(A_U=\E_U|R_i-R_j|\).
At a finite time \(t\), write \(A_M(t)=\E|R_{i,t}-R_{j,t}|\) for a fresh
game sampled from the state after \(t\) rounds and \(A_U(t)\) for the
expectation of the same absolute difference with a uniform pair of distinct
labels at that state. Both expectations include the randomness in the
state. In each ratio we take expectations before dividing.

\begin{proposition}[Relative opponent gaps]\label{prop:relative-gaps}
Fix \(\delta>0\).

\textup{(i)} For every invariant law, the actual-opponent mean gap
satisfies
\[
 Ka\le A_M\le\frac{K(1-a)+1/(e\beta)}{a}.
\]

\textup{(ii)} From zero ratings, \(A_M(t)\asymp1\) uniformly in
\(t\ge1\).

\textup{(iii)} Under \eqref{eq:width-W}, \(A_U\asymp B\) and
\(A_U(t)\asymp\min(\sqrt t,B)\) from zero for \(t\ge1\). Hence
\begin{align}
 \frac{A_M}{A_U}&\asymp B^{-1},\qquad
 V_N\asymp(A_U/A_M)^2,\label{eq:relative-stationary}\\
 \frac{A_M(t)}{A_U(t)}&\asymp\frac1{\min(\sqrt t,B)}\qquad(t\ge1),
 \label{eq:relative-transient}
\end{align}
with the last comparison for zero initial ratings.

\end{proposition}
\begin{proof}
The first balance controls stationary gaps. For a fresh game we hide
one past outcome to get a lower bound. From zero, the ranges of the
virtual locations within batches give an upper bound.

\emph{Stationary games.}
For each game,
\[
 a|R_i-R_j|-\frac1{e\beta}
 \le (R_i-R_j)(\widehat p_{ij}-p_{ij})
 \le (1-a)|R_i-R_j|.
\]
Indeed, orient the game so \(R_i\ge R_j\). Then
\(a-e^{-\beta(R_i-R_j)}\le\widehat p_{ij}-p_{ij}\le1-a\)
and \(x e^{-\beta x}\le1/(e\beta)\) for \(x\ge0\).
Under any invariant law the middle term averages to \(K\E_M Q_{ij}\)
by \eqref{eq:balance-square}. Using \(a(1-a)\le Q_{ij}\le1-a\)
gives both stated bounds.

\emph{A fresh game after \(t\ge1\) rounds.}
For the lower bound, choose a uniform label \(i\) independently.
Reveal the history through the matching in round \(t-1\) and
all outcomes in that round except the game between \(i\) and its
opponent \(k\). Given this information both outcomes have
probability at least \(a\). Let \(R^+\) and \(R^-\) be the two
possible rating vectors after that round. They differ only at
\(i\) and \(k\), by \(K\) in opposite directions.

Use the same fresh batch allocation, Poisson boundaries, and
uniform fractions in the two cases, independently of the hidden
outcome. With probability at least \(e^{-2K/\delta}\), the boundaries
miss both intervals between the alternative ratings, whose union
has length at most \(2K\). On this event all virtual locations
coincide in the two constructions, so \(i\) has the same opponent
\(j\). The absolute difference between the two signed gaps is \(K\),
or \(2K\) if \(j=k\). Conditional also on the fresh draws, the
expected absolute gap on this event is therefore at least
\[
 a\bigl(|R_i^+-R_j^+|+|R_i^--R_j^-|\bigr)\ge aK.
\]
Averaging gives \(A_M(t)\ge aK e^{-2K/\delta}\) for any initial law.

For the upper bound, consider a batch with label set \(I\) and
virtual locations as in Section~\ref{sec:batches}. The paired
intervals in virtual order have disjoint interiors, so their total
length is at most the virtual range. The virtual range is at most
the raw range plus the sum of the displacements over the batch.
The triangle inequality for the game gaps adds at most this same
sum again. Hence
\[
 \sum_{\substack{\{i,j\}\in M\\ \{i,j\}\subset I}}|R_i-R_j|
 \le \max_{k\in I}R_k-\min_{k\in I}R_k
      +2\sum_{k\in I}|Z_k-R_k|.
\]
Choose distinct labels at the raw extremes of each batch, even at ties.
Write \(|R_t|_{[1]}\ge\cdots\ge |R_t|_{[N]}\) for the ordered absolute ratings.
The sum of all raw ranges is bounded by the sum of the \(2q\)
largest absolute ratings, at most twice the sum of the \(q\) largest.
By Lemma~\ref{lem:virtual-displacement}, each mean absolute displacement given the state is \(2\delta/3\).
Averaging over the \(N/2\) games and taking expectations therefore gives
\[
 A_M(t)\le\frac4N\E\sum_{i=1}^q |R_t|_{[i]}+\frac{8\delta}{3}.
\]
Lemma~\ref{lem:extreme-ratings} in Appendix~\ref{app:extremes} and \(qB=N\) bound this uniformly
from zero.

\emph{Uniform pairs.}
In any centered state,
\[
 N|R_i|=\left|\sum_{j\ne i}(R_i-R_j)\right|
 \le\sum_{j\ne i}|R_i-R_j|
 \le\sum_{j\ne i}(|R_i|+|R_j|).
\]
Sum over \(i\) and divide by \(N(N-1)\). The uniform mean gap is at
least \(N/(N-1)\) times the mean absolute rating and at most twice
that mean.
Thus under \eqref{eq:width-W}, taking expectations and applying
Theorems~\ref{thm:stationary-scale} and~\ref{thm:zero-start-scale}
at order one gives \(A_U\asymp B\) and
\(A_U(t)\asymp\min(\sqrt t,B)\) from zero for \(t\ge1\).
Together with the actual-game bounds and \(V_N\asymp B^2\)
from \eqref{eq:stationary-scale}, these estimates give
\eqref{eq:relative-stationary} and~\eqref{eq:relative-transient}.
\end{proof}

Proposition~\ref{prop:relative-gaps} concerns first absolute
moments. For the information results in Section~\ref{sec:information},
we also record a variance floor and the second-moment identity
for actual opponents.
By conditioning on the pre-update state, matching and uniform label
in one stationary round, the law of total variance gives
\(V_N\ge K^2\E_M[p_{ij}(1-p_{ij})]\ge K^2a(1-a)>0\).
For the stationary actual-opponent rating correlation
\(\eta_R=\operatorname{Corr}_M(R_i,R_j)\), equal endpoint marginals give
\begin{equation}\label{eq:rating-correlation}
 \E_M(R_i-R_j)^2=2V_N(1-\eta_R).
\end{equation}


\section{Implications for rating and prediction}\label{sec:implications}
Section~\ref{sec:scale} shows that the mean absolute rating gap on
played games is of order one for every \(\delta>0\). Under
\eqref{eq:width-W}, the population rating standard deviation is of
order \(B\). We examine what this separation implies for information
about skill differences and the overall skill scale, for forecasts on
played games and uniform pairs, and for rating accuracy in the original
units. The analysis applies to any invariant law. The population lower
bounds in Section~\ref{sec:population-accuracy} use \eqref{eq:width-W}.

\subsection{Information on played games and rating dispersion}\label{sec:information}
The variance \(p_{ij}(1-p_{ij})\) plays two roles. It determines
the Fisher information \(\beta^2p_{ij}(1-p_{ij})\) in a game's
outcome about the opponents' skill difference, and it determines
the variance \(4K^2p_{ij}(1-p_{ij})\) of the noise that the outcome
adds to their rating gap. Both are largest for an evenly matched game.

Given the observed past and the initial ratings, the current ratings
are determined and the matching uses fresh randomness. The matching
factors in this conditional sequential likelihood are independent
of the skill parameter, and the information contributed by a round
is obtained from its outcome likelihood with the matching fixed.
We average this information over the stationary matching law, treating
the initial ratings as given.

For a game between \(i\) and \(j\), the score in the skill vector is
\(\beta(W_{ij}-p_{ij})(e_i-e_j)\), where \(e_i\) is the
\(i\)-th coordinate vector. Conditional independence across games
gives the mean Fisher information matrix for a round,
\[
 \mathcal I=\E\sum_{\{i,j\}\in M}
  \beta^2p_{ij}(1-p_{ij})(e_i-e_j)(e_i-e_j)^\top .
\]
Since \(\|e_i-e_j\|^2=2\), the trace is at most \(N\beta^2/4\).
Dividing by this maximum gives the normalized mean information
per game about the skill difference of its opponents:
\begin{equation}\label{eq:F}
 F=\frac{4\operatorname{tr}\mathcal I}{N\beta^2}
  =4\E_M[p_{ij}(1-p_{ij})]
  =1-\E_M(2p_{ij}-1)^2 .
\end{equation}
Thus \(4a(1-a)\le F\le1\), with equality at the upper end
when almost surely all played games are balanced.

Write \(V_\theta=N^{-1}\sum_i\theta_i^2\). For \(V_\theta>0\), the
information in the unit direction of the centered skill vector is
\begin{equation}\label{eq:S}
 S=\frac{\theta^\top\mathcal I\theta}{NV_\theta}
  =\frac{\beta^2}{2V_\theta}
    \E_M[p_{ij}(1-p_{ij})(\theta_i-\theta_j)^2].
\end{equation}
A common multiplier of all skills changes the scale of their
differences. The information per round about this multiplier at
the true skill vector is \(NV_\theta S\).

\begin{proposition}[Information and rating dispersion]\label{prop:information}
\textup{(i)} If \(V_\theta>0\), then
\begin{equation}\label{eq:direction-info}
 c_\tau(1-F)\le2V_\theta S\le1-F,\qquad
 c_\tau=\left(\frac{\beta\tau}{\sinh(\beta\tau)}\right)^2 .
\end{equation}
The same comparison holds for averages over any fixed sequence of
complete matchings.

\textup{(ii)} For every invariant law and every admissible skill vector,
including identical skills,
\begin{equation}\label{eq:info-variance}
\begin{split}
 2V_N(1-\eta_R)
 &=K^2F+\E_M\!\left[
   \{R_i-R_j-2K(\widehat p_{ij}-p_{ij})\}^2\right]\\
 &\ge K^2F.
\end{split}
\end{equation}
\end{proposition}
\begin{proof}
\textit{(i)}
On \([0,\beta\tau]\), convexity places \(\sinh x\) between its
tangent at zero and its chord, so \(x\le\sinh x\le x/\sqrt{c_\tau}\).
For \(x=\beta|\theta_i-\theta_j|/2\), the logistic formula gives
\((2p_{ij}-1)^2=4p_{ij}(1-p_{ij})\sinh^2 x\). Hence
\[
 c_\tau(2p_{ij}-1)^2
 \le\beta^2(\theta_i-\theta_j)^2p_{ij}(1-p_{ij})
 \le(2p_{ij}-1)^2 .
\]
The squared imbalance \((2p_{ij}-1)^2\) averages to \(1-F\).
Thus \eqref{eq:F}--\eqref{eq:S} give \eqref{eq:direction-info} for
\(V_\theta>0\), also on averaging over any fixed sequence of complete
matchings.

\textit{(ii)} Take a stationary game and keep the same two players after
the update, denoting their new ratings by \(R_i',R_j'\).
Conditional on \(R,M\) and all outcomes in the round, \(i\) is
uniform by construction and \(j=M(i)\) is uniform since \(M\)
permutes the labels. By stationarity,
\(\E_M[(R_i')^2]=\E_M[(R_j')^2]=V_N\).
The sum of their ratings is conserved, so
\[
 \E_M[(R_i'-R_j')^2]
 =4V_N-\E_M[(R_i+R_j)^2]=\E_M[(R_i-R_j)^2].
\]
By \eqref{eq:elo}, the updated gap is
\[
 R_i'-R_j'=R_i-R_j-2K(\widehat p_{ij}-p_{ij})+2K(W_{ij}-p_{ij}).
\]
Given \(R,M,i,j\), the last term has mean zero and variance
\(4K^2p_{ij}(1-p_{ij})\). Squaring and averaging thus gives
\eqref{eq:info-variance} by \eqref{eq:F} and \eqref{eq:rating-correlation}.
The variance floor \(V_N\ge K^2a(1-a)>0\) in Section~\ref{sec:gaps}
ensures that \(\eta_R\) is defined even for identical skills.
\end{proof}

Games between similar skills can be highly informative about the
difference between their two opponents while contributing little
information about the scale of all skills. In particular,
\eqref{eq:direction-info} gives \(S\to0\) when \(F\to1\)
along families with skill variance bounded away from zero.
The increase in \(F\) reported in Section~\ref{sec:numerics} is
empirical, and the limit \(F\to1\) as \(B\to\infty\) remains open
for general nonconstant skills.
The corresponding information for a full round depends also on
the population size through the factor \(NV_\theta\).

The same balanced games inject more noise into the rating gap.
Equation~\eqref{eq:info-variance} gives
\[
 V_N\ge\frac{K^2F}{2(1-\eta_R)},\qquad
 1-\eta_R\ge\frac{K^2F}{2V_N}\gtrsim B^{-2}.
\]
The second bound uses Theorem~\ref{thm:existence} and
\(F\ge4a(1-a)\). By Proposition~\ref{cor:rank-correlation}
it gives \(1-\eta_R\gtrsim 1-\rho_{\mathrm{rank}}\).
This comparison is one-sided, and a bound of order one on the
mean squared rating gap between actual opponents remains open.
The first inequality quantifies the dispersion required to sustain
a high actual-opponent correlation.

\emph{Local response to a scale error.}
Hold the matching law defining \(\mathcal I\) fixed.
For a realized matching \(M\), write \(L_M\) for the conditional
log likelihood of the round's outcomes as a function of the
candidate skills. The Elo increment is \((K/\beta)\nabla L_M(R)\).
At \(R=(1+\lambda)\theta\), a first-order expansion at
\(\lambda=0\) gives
\[
 \frac{\theta^\top\E[\Delta R]}{NV_\theta}
       =-\frac{KS}{\beta}\lambda+O(\lambda^2)
       \qquad(V_\theta>0).
\]
Indeed, the expected score vanishes at \(\theta\), and its
derivative in the direction \(\theta\), averaged over matchings,
is \(-\mathcal I\theta\). At \(\lambda=0\), the projected increment
\(\theta^\top\Delta R/(NV_\theta)\) has variance
\(K^2 S/(\beta^2 NV_\theta)\) by the score covariance identity.
Thus \(S\) determines the local mean correction and update noise
in the skill direction for this fixed matching law.

\subsection{Loss, identification and calibration on played games}\label{sec:prediction}
For Bernoulli probabilities \(u,v\in(0,1)\), let
\[
 \KL(u\Vert v)=u\log\frac{u}{v}
                 +(1-u)\log\frac{1-u}{1-v}.
\]
Natural logarithms are used throughout.
The mean excess log loss of Elo on played games is
\(\mathcal R_M=\E_M\KL(p_{ij}\Vert\widehat p_{ij})\).
A separate question is what skills the collection of Elo forecasts
identifies. To answer it, we fit a Bradley--Terry model to those
forecasts using the stationary fitting objective
\(\E_M\KL(\widehat p_{ij}\Vert p_\beta(\vartheta_i-\vartheta_j))\).

\begin{proposition}[Loss and identification on played games]\label{prop:identification}
For every invariant law, the following hold.\par\nopagebreak[4]
\textup{(i)} The mean excess log loss satisfies
\begin{equation}\label{eq:regret-bounds}
 \frac{\beta K a(1-a)}{1+1/[2a(1-a)]}
          \le\mathcal R_M\le\beta K(1-a).
\end{equation}

\textup{(ii)} For every fixed candidate skill vector \(\vartheta\in\R^N\),
\begin{equation}\label{eq:identification}
\begin{split}
 \E_M\KL(\widehat p_{ij}\Vert p_\beta(\vartheta_i-\vartheta_j))
 &=\E_M\KL(\widehat p_{ij}\Vert p_{ij})\\
 &\quad+\E_M\KL(p_{ij}\Vert p_\beta(\vartheta_i-\vartheta_j)).
\end{split}
\end{equation}
The stationary fitting objective is uniquely minimized by \(\theta\)
over centered candidate vectors.

\textup{(iii)} The sum of the two mean divergences satisfies
\begin{equation}\label{eq:regret-sym}
\begin{split}
 \mathcal R_M+\E_M\KL(\widehat p_{ij}\Vert p_{ij})
 &=\beta K\E_M Q_{ij}\\
 &=\beta K\left\{\frac F4+\E_M(\widehat p_{ij}-p_{ij})^2\right\}.
\end{split}
\end{equation}
\end{proposition}
\begin{proof}
The identities follow by comparing a proposed gap \(x\) with
the true skill gap. The change in expected log loss is affine in
the win probability \(u\). Indeed, in
\(\KL(u\Vert p_\beta(x))-\KL(u\Vert p_{ij})\)
the entropy cancels, leaving slope \(\beta(\theta_i-\theta_j-x)\).
Comparing its values at \(p_{ij}\) and \(\widehat p_{ij}\) gives
\[
\begin{split}
 &\KL(\widehat p_{ij}\Vert p_\beta(x))-\KL(\widehat p_{ij}\Vert p_{ij})\\
 &\quad=\KL(p_{ij}\Vert p_\beta(x))
    +\beta(\widehat p_{ij}-p_{ij})(\theta_i-\theta_j-x).
\end{split}
\]
For \(0<u<1\) and \(z\in\R\), the expected log loss gives
\[
 \KL(u\Vert p_\beta(z))
 \le\log(1+e^{\beta z})-\beta uz\le\log 2+\beta|z|.
\]
Apply this with \(z=x\) or \(z=\theta_i-\theta_j\).
Theorem~\ref{thm:existence} gives finite first moments, so
all terms in both applications below are integrable.

\emph{A fixed candidate.}
Set \(x=\vartheta_i-\vartheta_j\). The last term averages to zero
by \eqref{eq:balance-label} with \(f=\theta-\vartheta\), proving
\eqref{eq:identification}. The excess over the value at \(\theta\)
is thus an average of nonnegative divergences. Every distinct pair
has positive stationary probability by Lemma~\ref{lem:matching-regularity}(ii). Thus zero excess
requires all candidate probabilities to equal the true ones.
Since \(p_\beta\) is strictly increasing, all pair differences agree.
Centering removes the common additive constant.

\emph{Current ratings.}
Set \(x=R_i-R_j\). Now the first divergence vanishes and the last
term averages to \(-\beta K\E_M Q_{ij}\) by \eqref{eq:balance-square}
and \eqref{eq:balance-label} with \(f=\theta\).
This proves the first equality in \eqref{eq:regret-sym}.
The second follows from \eqref{eq:Qij} and \eqref{eq:F}.
For \(u,v\in(0,1)\),
\[
 2(u-v)^2\le\KL(u\Vert v)\le\frac{(u-v)^2}{v(1-v)}.
\]
The lower bound follows by Taylor expansion in \(u\) at the
minimum \(v\), since the second derivative is \(1/[u(1-u)]\ge4\).
The upper bound follows by applying \(\log t\le t-1\) to both logs.
Using the lower bound for the forward divergence and the upper bound
for the reverse gives \(\E_M\KL(\widehat p_{ij}\Vert p_{ij})\le
\mathcal R_M/[2a(1-a)]\). Now \eqref{eq:regret-sym} and
\(a(1-a)\le Q_{ij}\le1-a\) give \eqref{eq:regret-bounds}.
\end{proof}

The bounds in \eqref{eq:regret-bounds} are proportional to
\(\beta K\), with constants depending on \(a\). The outcome
variance contributes \(\beta KF/4\) to the sum of the two divergences
in \eqref{eq:regret-sym}. Using this contribution and the comparison
of the divergences in the proof gives
\(\mathcal R_M\ge\beta KF/\{4(1+1/[2a(1-a)])\}\), at least as large
as the lower bound in \eqref{eq:regret-bounds} since \(F\ge4a(1-a)\).
Despite this positive excess loss, \eqref{eq:identification}
identifies the true skills through the stationary fitting objective.

\begin{corollary}[Calibration on played games]\label{cor:played-calibration}
For every invariant law, the mean forecast for each player agrees
with that player's mean win probability:
\[
 \E_M[\widehat p_{ij}-p_{ij}\mid i=k]=0
 \qquad(1\le k\le N).
\]
For the higher-rated player, the mean forecast error weighted by
the absolute rating gap is positive. More precisely,
\[
 \E_M[(R_i-R_j)(\widehat p_{ij}-p_{ij})]
 =K\E_M Q_{ij}\ge Ka(1-a)>0.
\]
Consequently calibration conditional on the rating gap fails.
\end{corollary}
\begin{proof}
Use \eqref{eq:balance-label} with \(f\) the indicator of label \(k\).
Reversing the orientation of the game in the term with \(f_j\)
gives \(2\E_M[\widehat p_{ij}-p_{ij}\mid i=k]/N=0\).
The positive expectation follows from \eqref{eq:balance-square}
and \(Q_{ij}\ge a(1-a)\). Orienting each game toward the higher-rated
player leaves the product unchanged and makes the rating gap
nonnegative. If the mean forecast error were zero conditional
on \(R_i-R_j\), the product would have mean zero.
\end{proof}

Per-player mean calibration and identification come from the same
stationary balance \eqref{eq:balance-label} for fixed label vectors.
The quadratic balance \eqref{eq:balance-square} records the
aggregate gap-weighted overstatement that
offsets the positive second moment of the updates. These two
checks on calibration therefore address different aspects of the
same forecasts.

\subsection{Uniform-pair prediction and accuracy of raw ratings}\label{sec:population-accuracy}
Sample a uniform pair of distinct labels at the same stationary
rating state, independently of the matching, as in
Section~\ref{sec:gaps}. Write \(\mathcal R_U=\E_U\KL(p_{ij}\Vert\widehat p_{ij})\).
To assess the ratings themselves, compare them with skills in
their original units and after a common change of scale.

\begin{proposition}[Uniform-pair loss and rating error]\label{prop:population-accuracy}
For every invariant law the following hold.

\textup{(i)} The mean excess log loss on uniform pairs satisfies
\begin{equation}\label{eq:uniform-loss-gaps}
 a\beta A_U-\log 2\le\mathcal R_U
     \le\log 2+(1-a)\beta A_U.
\end{equation}
In particular \(\mathcal R_U\lesssim B\) for every \(\delta>0\).
Under \eqref{eq:width-W}, \(\mathcal R_U\asymp B\) for all
admissible \(B\ge B_0\), with \(B_0\) depending only on the
parameters and the common width-condition data.

\textup{(ii)} When \(V_\theta>0\), let
\[
 \gamma=\frac{\E_\pi[N^{-1}\sum_i R_i\theta_i]}
                {\sqrt{V_NV_\theta}} .
\]
This is the Pearson correlation of the rating and skill of a
uniformly sampled player under the invariant law. Then
\begin{align}
 \E_\pi\!\left[\frac1N\sum_i(R_i-\theta_i)^2\right]
  &=(\sqrt{V_N}-\sqrt{V_\theta})^2+
      2(1-\gamma)\sqrt{V_NV_\theta},\label{eq:rating-error-decomposition}\\
 \min_{c\in\R}\E_\pi\!\left[\frac1N\sum_i(cR_i-\theta_i)^2\right]
  &=V_\theta(1-\gamma^2),\label{eq:optimally-scaled-error}
\end{align}
where \(c\) is one fixed constant for the invariant law.
For identical skills the raw error is \(V_N\). For every skill vector,
under \eqref{eq:width-W} the raw error is
\(V_N(1+O(B^{-1}))\) as \(B\to\infty\).
\end{proposition}
\begin{proof}
\textit{(i)} Orient the uniform pair with \(R_i\ge R_j\), which leaves
the divergence unchanged. The expected log loss is then
\[
 \log(1+e^{\beta(R_i-R_j)})-\beta p_{ij}(R_i-R_j)
 =\beta(1-p_{ij})(R_i-R_j)+\log(1+e^{-\beta(R_i-R_j)}).
\]
The coefficient \(1-p_{ij}\) lies in \([a,1-a]\). Both the last
logarithm and the true Bernoulli entropy lie in \([0,\log2]\).
Subtracting the entropy and averaging gives
\eqref{eq:uniform-loss-gaps}. Since
\(A_U\le 2\sqrt{V_N}\lesssim B\) by Theorem~\ref{thm:existence},
the upper bound holds for every positive band width.
Under \eqref{eq:width-W}, Proposition~\ref{prop:relative-gaps}
gives \(A_U\gtrsim B\). The linear term in the lower bound
then dominates \(\log 2\) for all sufficiently large admissible \(B\).

\textit{(ii)} Expand the first square and substitute the definition
of \(\gamma\). For the second identity, minimize the quadratic
\(c^2V_N-2c\gamma\sqrt{V_NV_\theta}+V_\theta\).
The variance floor in Section~\ref{sec:gaps} gives \(V_N>0\), so
the minimizer is \(c=\gamma\sqrt{V_\theta/V_N}\).
When \(V_\theta=0\), centering gives \(\theta=0\).
The absolute deviation of the raw error from \(V_N\) is at
most \(V_\theta+2\sqrt{V_NV_\theta}\). Since
\(V_\theta\le\tau^2\), Theorem~\ref{thm:stationary-scale}
under \eqref{eq:width-W} gives the stated relative error.
\end{proof}

Together with Proposition~\ref{prop:identification}, this shows why
the choice of comparison pairs matters for evaluating Elo.
Under \eqref{eq:width-W}, the mean rating gap between uniformly
sampled players and their mean excess log loss are both of order
\(B\) for large \(B\). On played games the loss stays of order one.
The same growth of the rating scale explains how raw rating error
can grow even when ratings are highly correlated with skills.
Equation~\eqref{eq:optimally-scaled-error} quantifies the improvement
available from a single rescaling chosen with knowledge of the true
skills and the invariant law. For forecast evaluation the intended
pair distribution is part of the specification, just as the rating
units are part of a comparison of numerical skill accuracy.
Section~\ref{sec:numerics} examines how these quantities vary with
\(B\) in the simulations.


\section{Numerical illustrations}\label{sec:numerics}
We illustrate the theoretical predictions for rating dispersion,
opponent correlations and gaps, the formation of the rating scale over
time, and the implications of rating-based matching for information
and predictive accuracy.

\subsection{Stationary rating dispersion and opponent gaps}
Under \eqref{eq:width-W}, Theorem~\ref{thm:stationary-scale} gives
\(V_N\asymp B^2\asymp(1-\rho_{\mathrm{rank}})^{-1}\).
Proposition~\ref{prop:relative-gaps} gives \(A_M\asymp1\),
\(A_U\asymp B\) and \(A_M/A_U\asymp B^{-1}\).
We vary \(B\) at fixed population size, skills and update
parameters, and vary \(N\) at fixed \(B\) to illustrate population
uniformity.

\emph{Design.}
In the main series we take \(N=1024\), equally spaced (grid) skills
\(\theta_i=-1+2(i-1)/(N-1)\), \(K=0.5\), \(\beta=1\),
\(\tau=1\) and \(\delta=0.1\), with equally sized batches of size
\(B=2,4,8,16,32,64\). Both width tests \eqref{eq:width-D} and
\eqref{eq:width-N} and the uniqueness condition \(K\beta\le4\) hold.
For each setting we simulate eight independent paths, four from zero
and four from randomly permuted, equally spaced centered ratings with
standard deviation \(B\). We estimate stationary quantities by
averaging over a later portion of each path and across paths,
extending the simulations as needed to pass the prescribed
diagnostic checks. All reported settings pass the primary checks.
Uniform-pair gaps are computed exactly at sampled states and
uniform-pair losses are estimated using additional uniform matchings.
The replication materials accompanying the preprint as arXiv ancillary
files specify the averaging periods, diagnostics, sampling and
uncertainty calculations and report all experiments. They include
simulation and figure-generation code and the summarized results.
The archived path-level files are not included, but the simulations
can be rerun from the supplied settings and seeds.

\begin{figure}[!htb]
\centering
\includegraphics[width=\linewidth]{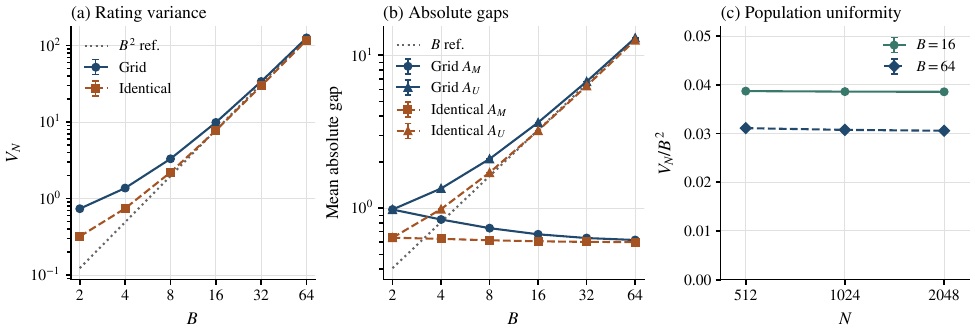}
\caption{Stationary rating dispersion and opponent gaps.
Panels (a)--(b): grid and identical skills, \(N=1024\).
Panel (c): grid skills, \(B=16,64\), \(N=512,1024,2048\).
In all panels, \(\delta=0.1\).
Error bars show approximate 95\% confidence intervals,
generally smaller than the plotting symbols. Dotted reference lines
in (a)--(b) have slopes 2 and 1, respectively, and are anchored at the
grid estimates at \(B=64\).}
\label{fig:numeric-scale}
\end{figure}

Figure~\ref{fig:numeric-scale}(a) shows a large increase in
population variance as matching becomes more local. In the grid
series, the variance rises from 0.737 at \(B=2\) to 125.962 at
\(B=64\), with a descriptive log--log slope of 1.836 over
\(B=16,32,64\), close to the predicted power 2.
To isolate dispersion generated by the rating process itself, we
repeat the experiment with identical skills (\(\theta_i=0\)).
At \(B=64\) the variance is 117.682, close to the grid estimate,
and the corresponding slope over the three largest batch sizes is
1.961.

Panel (b) compares the mean absolute rating gaps of actual
opponents and uniform pairs. In the grid series, as \(B\) increases
from 2 to 64, \(A_M\) falls from 0.9794 to 0.6193 while
\(A_U\) rises to 12.9717, leaving the former gap at about 4.8\%
of the latter. Over \(B=16,32,64\), the descriptive log--log
slopes for \(A_U\) and \(A_M/A_U\) are 0.918 and \(-0.980\),
close to the predicted powers 1 and \(-1\). The gap between these
scales is present in both skill configurations. Consistent with this
increasing locality, both \(\rho_{\mathrm{rank}}\) and the estimated
actual rating correlation \(\eta_R\) rise from near zero to about
0.997 in the grid series. At \(B=64\), the scaled deficits
\(B^2(1-\eta_R)\) and \(B^2(1-\rho_{\mathrm{rank}})\) are
11.81 and 11.12, respectively. The theoretical lower bound
\(K^2F/(2V_N)\) in Proposition~\ref{prop:information} is
about one third of the estimated actual correlation deficit at
this setting.

Panel (c) illustrates the population-uniform scale estimate
by varying \(N\) at fixed \(B=16,64\). At either batch size,
\(V_N/B^2\) changes little as \(N\) rises from 512 to 2048.
For \(B=64\), the variance estimates range from 125.230 to
127.413 and the relative gaps are all about 0.048.

\subsection{Formation of the rating scale from zero}
\begin{figure}[!htb]
\centering
\includegraphics[width=\linewidth]{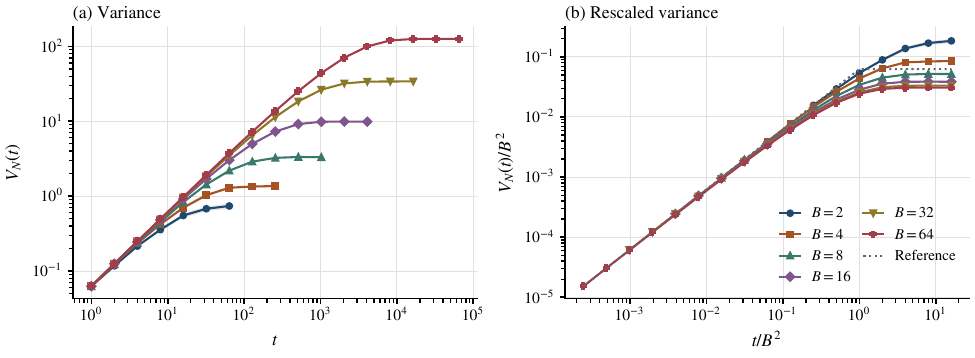}
\caption{Formation from zero ratings (grid skills).
Shaded bands show approximate 95\% confidence intervals based on
the four paths at each positive time and are generally narrow on the
logarithmic scale. The reference curve in (b) is
\((K^2/4)\min(t/B^2,1)\), with coefficient given by the first-round
variance.}
\label{fig:numeric-formation}
\end{figure}

Under \eqref{eq:width-W}, Theorem~\ref{thm:zero-start-scale}
gives \(V_N(t)\asymp\min(t,B^2)\) from zero, identifying \(B^2\)
as the time scale of dispersion formation. Figure~\ref{fig:numeric-formation}
plots the variance \(V_N(t)\) against time \(t\) in panel (a)
and the rescaled variance \(V_N(t)/B^2\) against rescaled time
\(t/B^2\) in panel (b), averaging the four zero-start paths per grid setting at each recorded
time.

The variance initially grows approximately linearly in time and then
levels off at a batch-size-dependent scale. The rescaled curves show
this transition around the predicted time scale. For \(B=64\),
the mean variance is 99.851 at \(t=B^2\) and 125.580 at \(t=4B^2\),
compared with the stationary estimate 125.962.

\subsection{Information, prediction and rating accuracy}
We vary \(B\) in the grid series to examine which skill comparisons
are played, how much information they carry, and how forecasts
perform under the two sampling laws in Section~\ref{sec:implications}.

\begin{figure}[!ht]
\centering
\includegraphics[width=\linewidth]{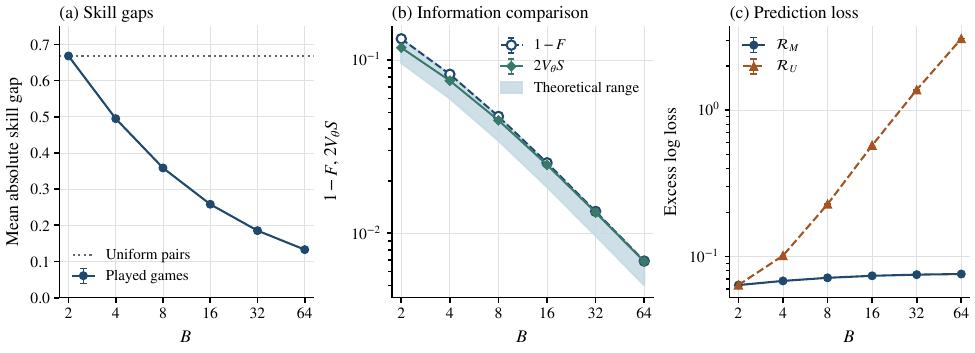}
\caption{Skill gaps, information and excess log loss (nats per game)
for grid skills. Error bars show approximate 95\% confidence intervals,
generally smaller than the plotting symbols. The horizontal line in
(a) is the exact mean absolute skill gap for uniform pairs.
In (b), \(1-F\) is the deficit from maximal normalized information
per game. Shading shows the theoretical range
\([c_\tau(1-F),1-F]\) for \(2V_\theta S\) at the estimates of \(F\).
In (c), \(\mathcal R_M\) and \(\mathcal R_U\) denote the losses
on played games and uniform pairs, respectively.}
\label{fig:numeric-information}
\end{figure}

Figure~\ref{fig:numeric-information}(a) compares the mean absolute
skill gaps of actual opponents and uniform pairs. As \(B\) increases
from 2 to 64, the gap on played games falls from 0.6681 to 0.1328,
about one fifth of the uniform-pair mean of 0.6680.

In panel (b), \(F\) increases from 0.8672 to 0.9931, so the
plotted deficit \(1-F\) falls. Meanwhile \(2V_\theta S\) falls from
0.11793 to 0.00685. The games in this series become more informative
about their own skill differences and less informative about the
overall skill scale. The ratio \(2V_\theta S/(1-F)\) increases from
0.888 to 0.993, within the band from
Proposition~\ref{prop:information}(i) and nearer its upper edge
as the skill gaps narrow.

At \(B=2\), the two losses in panel (c) coincide in theory because
every player has a uniformly sampled opponent. As \(B\) increases
to 64, the estimated played-game loss changes from 0.0637 to
0.0758 and the uniform-pair loss rises from 0.0638 to 3.0731.
These estimates illustrate the separation between the two losses
in Propositions~\ref{prop:identification}
and~\ref{prop:population-accuracy}. A forecast evaluation based on
played games therefore describes a different set of comparisons
from one based on uniformly sampled players.

The error decomposition in Proposition~\ref{prop:population-accuracy}(ii)
shows how rating scale and association differ in this series.
As \(B\) increases from 2 to 64, the rating--skill correlation
\(\gamma\) rises from 0.760 to 0.980, while the mean squared error
of raw ratings rises from 0.317 to 113.586. At \(B=64\) the
squared difference in standard deviations accounts for 113.324 of that
error in \eqref{eq:rating-error-decomposition}. With the optimal
fixed rescaling in \eqref{eq:optimally-scaled-error} chosen separately
at each \(B\), the error decreases from 0.141 at \(B=2\) to
0.013 at \(B=64\).


\section{Concluding remarks}\label{sec:concluding}

The results of this article show that rating dispersion is an endogenous
property of the matching and update rules, rather than simply a
reflection of the dispersion of skills. Several mathematical questions
arise from the present analysis.

A first question concerns the robustness of the scale estimates to
changes in the matching rule. The upper and lower drift arguments rely
on different geometric properties: lower bounds on the expected number
of games crossing arbitrary cuts and upper bounds on the total length
of paired intervals after clipping the virtual locations, respectively.
It would be useful to formulate general conditions on rating-dependent
matching laws under which these two properties yield the same variance
scaling. Even within the present model, it remains to be determined
whether the width condition \eqref{eq:width-W} can be relaxed.

A second question is whether the mean squared rating gap on played
games admits a population-uniform upper bound of order one. Under
\eqref{eq:width-W}, such a bound would sharpen the one-sided comparison
in Section~\ref{sec:information} to
\[
 1-\eta_R\asymp 1-\rho_{\mathrm{rank}}.
\]
Establishing this comparison would clarify how the geometry of matching
in rank space is reflected in the geometry of the stationary rating
distribution.

A related but distinct question concerns the skill differences between
actual opponents. A bound on rating gaps alone does not establish that
skill gaps become small. It remains to identify conditions on sequences
of skill arrays under which
\[
 \E_M[(\theta_i-\theta_j)^2]\longrightarrow 0
 \qquad\text{as }B\to\infty,
\]
and to determine the rate of convergence when it occurs. This would
clarify when increasingly local comparisons in rating space also lead
to increasingly balanced games in terms of true skills, and quantify
the resulting loss of information about the overall skill scale.

Finally, the time scale for the formation of rating dispersion need not
coincide with the time scale for convergence to stationarity. Obtaining
quantitative convergence bounds and determining their dependence on the
population size and batch size would provide a fuller description of the
dynamics beyond the moment estimates established here.


\appendix

\section{Technical proofs}\label{app:tech}
Appendix~\ref{app:width} verifies the width tests for the variance
lower bounds, and Appendix~\ref{app:extremes} controls the largest
ratings for the finite-time bound on opponent gaps.
Appendix~\ref{app:stability-uniqueness} proves the replay lemma used
for uniqueness and convergence of time averages.
Appendix~\ref{app:arrival-equivalence} verifies the arrival-order
interpretation of the matching rule in Section~\ref{sec:batches}.

\subsection{Verification of the width conditions}\label{app:width}
For each test, we choose \(\ell\in\{0,1\}\) and \(b_*>0\) and seek a
convex, nondecreasing envelope \(\Psi\) with \(\Psi(0)=0\) that satisfies
\[
 U_\ell(x,y)\le\Psi(|x|)\quad(x\in\R,\ |y|\le2\tau),
 \qquad \E\Psi(2T)<Kb_* .
\]
These are the two requirements in \eqref{eq:width-W}. We first bound
the slope of \(U_\ell\), then construct an envelope whose expected value
can be bounded using the displacement law.

\emph{Slope bound.}
Differentiating \eqref{eq:width-function} gives
\[
 \partial_xU_\ell
 =(p_\beta(x)-p_\beta(y))(1-2Kp_\beta'(x))
   +xp_\beta'(x)+\ell yp_\beta'(x).
\]
For \(|y|\le2\tau\), the probability difference is at most \(1-a\)
in absolute value. Since \(p_\beta'\le L_\beta\) and
\(|xp_\beta'(x)|\le\beta|x|e^{-\beta|x|}\le1/e\), we obtain
\[
 |\partial_xU_\ell|
 \le (1-a)(1+2KL_\beta)+1/e+2\tau L_\beta=C_U,
\]
which is \eqref{eq:width-slope}.

\emph{Common envelope.}
For \(C,s>0\), set
\[
 \Psi(r)=\max_{0\le z\le s}\{rz-z^2/(4C)\}
        =C\bigl\{r^2-(r-s/(2C))_+^2\bigr\},\qquad r\ge0,
\]
where \((\cdot)_+\) denotes the positive part. This function is convex
and nondecreasing. It follows \(Cr^2\) up to \(s/(2C)\) and then
follows the tangent there. By Lemma~\ref{lem:virtual-displacement},
\(\E T^2=\delta^2\) and \(T\) has unbounded support, so
\[
 \E\Psi(2T)=4C\delta^2-C\E\bigl[(2T-s/(2C))_+^2\bigr]
             <4C\delta^2.
\]
Thus \(4C\delta^2\le Kb_*\) suffices for the strict margin in
\eqref{eq:width-W}, including at equality. The choices in the two tests are
\[
\begin{array}{c@{\quad}cccc@{\qquad}l}
 \text{Test}&\ell&b_*&C&s&4C\delta^2\le Kb_*\text{ reads}\\[2pt]
 \eqref{eq:width-D}&0&a(1-a)&1/(4K)&1-a&\delta\le K\sqrt{a(1-a)}\\[2pt]
 \eqref{eq:width-N}&1&1/4&C_L&C_U&\delta^2\le K/(16C_L).
\end{array}
\]
These choices depend only on the common model parameters. It remains
to check the envelope inequality for each row.

\emph{Test \eqref{eq:width-D}.}
For \(|y|\le2\tau\), \(p_\beta(y)(1-p_\beta(y))\ge b_*\).
Take \(z=|p_\beta(x)-p_\beta(y)|\le s\) in the definition of the
envelope. Then \eqref{eq:width-function} gives
\[
 U_0(x,y)\le |x|z-Kz^2\le\Psi(|x|).
\]

\emph{Test \eqref{eq:width-N}.}
We first prove \(U_1(x,y)\le C_Lx^2\) for all real \(x,y\) with
\(b_*=1/4\). The resulting quadratic coefficient is independent
of the skill bound. Write \(u=p_\beta(x)-1/2\) and
\(v=p_\beta(y)-1/2\), so \(p_\beta(y)(1-p_\beta(y))=1/4-v^2\) and
\[
 U_1(x,y)=(x+y)(u-v)-K(u-v)^2+Kv^2.
\]
Simultaneous sign reversal preserves this expression. We may
therefore take \(x\ge0\), in which case \(0\le u\le L_\beta x\).

If \(y\ge0\), the monotonicity and slope bound of \(p_\beta\) give
\((x-y)(u-v)\ge(u-v)^2/L_\beta\). Consequently,
\((x+y)(u-v)\le2x(u-v)-(u-v)^2/L_\beta\). Also
\(0\le v=u-(u-v)\le L_\beta x-(u-v)\). Substitution and completion
of the square give
\[
\begin{aligned}
 U_1&\le2x(u-v)-(1/L_\beta+K)(u-v)^2
                        +K\bigl(L_\beta x-(u-v)\bigr)^2\\
 &= C_Lx^2-\frac{(u-v-L_\beta(1-KL_\beta)x)^2}{L_\beta}.
\end{aligned}
\]

If \(y<0\), then \(y\le v/L_\beta\), \(u-v>0\), and \(uv\le0\).
Thus \((x+y)(u-v)\le(x+v/L_\beta)(u-v)\) and
\(-K(u-v)^2+Kv^2=-Ku^2+2Kuv\le-Ku^2\). The maximum of
\((x+v/L_\beta)(u-v)\) over real \(v\) is \((L_\beta x+u)^2/(4L_\beta)\).
Using this bound and adding the nonnegative term \(K^2L_\beta u^2\)
gives
\[
\begin{aligned}
 U_1&\le \frac{(L_\beta x+u)^2}{4L_\beta}-Ku^2\\
 &\le \frac{L_\beta x^2}{4}+\frac{xu}{2}
             +\frac{(KL_\beta-1/2)^2}{L_\beta}u^2
 \le C_Lx^2.
\end{aligned}
\]
The last step uses \(0\le u\le L_\beta x\).

To obtain the envelope inequality, return to \(|y|\le2\tau\) and set
\(r_0=C_U/(2C_L)\). For \(|x|\le r_0\), the quadratic bound gives
\(U_1(x,y)\le\Psi(|x|)\). For \(|x|>r_0\), apply
\eqref{eq:width-slope} between \(x\) and \(\operatorname{sgn}(x)r_0\)
and use the quadratic bound at the latter point to obtain
\[
\begin{aligned}
 U_1(x,y)&\le U_1(\operatorname{sgn}(x)r_0,y)+C_U(|x|-r_0)\\
         &\le C_Lr_0^2+C_U(|x|-r_0)=\Psi(|x|),
\end{aligned}
\]
completing the verification of \eqref{eq:width-W}.

\subsection{Extreme ratings and finite-time opponent gaps}\label{app:extremes}
Write \(|R_t|_{[1]}\ge\cdots\ge|R_t|_{[N]}\) for the ordered absolute
ratings after \(t\) rounds. Take \(b_0=b_{\max}\) and \(b=b_0/B\).
In the proof of Proposition~\ref{prop:relative-gaps}(ii), the contribution
of the batch ranges to \(A_M(t)\) is at most \(4/B\) times the expected
mean of the \(q=N/B\) largest absolute ratings. The mean of
\(e^{b|R_t|_{[i]}}\) over these ranks is at most \(2BM_b(R_t)\), and
\eqref{eq:iterated-drift} bounds its expectation from zero by \(4B\).
Jensen's inequality then gives \((B/b_{\max})\log(4B)\) for the
expected mean absolute rating at these ranks. The following bound
removes the extra logarithm.

\begin{lemma}[Uniform upper-tail average]\label{lem:extreme-ratings}
Start from \(R_0=0\). For every \(\delta>0\),
\begin{equation}\label{eq:extreme-moment}
 \sup_{t\ge0}\E\left[\frac1q\sum_{i=1}^{q}e^{b|R_t|_{[i]}}\right]\le128.
\end{equation}
Consequently the expected mean of the \(q\) largest absolute ratings is
at most \((B/b_{\max})\log128\) at every integer time \(t\ge0\).
\end{lemma}
\begin{proof}
To offset the factor \(B\) from selecting the largest ratings, we bound
higher exponential moments and take the corresponding roots. We keep the
negative drift term involving \(M_s^{\mathrm{top}}\) in
Lemma~\ref{lem:cosh-drift} and control the remaining summands of \(M_s\)
using \(M_{s/2}\). Define \(J_r=(64r^2M_{rb})^{1/r}\) for powers of two
\(r\) with \(2r^2\le B\).

\smallskip
\noindent\textit{Step 1. Compare successive exponents.}
Fix an admissible \(r\ge2\). The largest \(q\) summands of \(M_{rb}\)
contribute \(M_{rb}^{\mathrm{top}}/B\). Every other summand is at most
\(M_{rb}^{\mathrm{top}}\), so \(\cosh(2w)\le2\cosh^2(w)\) gives
\[
 \cosh(rbR_i)\le\sqrt{2M_{rb}^{\mathrm{top}}}\,\cosh(rbR_i/2)
\]
for these remaining summands. Summing and using \(2uv\le u^2+v^2\)
with \(u=\sqrt{M_{rb}^{\mathrm{top}}/(2r^2)}\) and \(v=rM_{rb/2}\) gives
\[
 M_{rb}\le \frac{M_{rb}^{\mathrm{top}}}{B}
      +\sqrt{2M_{rb}^{\mathrm{top}}}\,M_{rb/2}
 \le \frac{M_{rb}^{\mathrm{top}}}{r^2}+r^2M_{rb/2}^2,
\]
where the last step uses \(2r^2\le B\). Since
\(J_{r/2}^r=(16r^2M_{rb/2})^2\), multiplication by \(64r^2\) gives
\(J_r^r\le64M_{rb}^{\mathrm{top}}+J_{r/2}^r/4\).
By Bernoulli's inequality, \((1-1/r)^{r/2}\ge1/2\), so
\((1-1/r)^r\ge1/4\). Consequently,
\[
 J_r^{r-1}\big[J_r-(1-1/r)J_{r/2}\big]\le64M_{rb}^{\mathrm{top}}.
\]
If the bracket is positive, the left-hand side is at most
\(J_r^r-[(1-1/r)J_{r/2}]^r\). Otherwise the left-hand side is nonpositive.

\smallskip
\noindent\textit{Step 2. Bound the drift of \(J_r\).}
Jensen's inequality and the concave tangent bound for
\(m\mapsto(64r^2m)^{1/r}\) give
\[
 (\mathcal P-I)J_r\le\frac{J_r}{rM_{rb}}(\mathcal P-I)M_{rb}.
\]
Lemma~\ref{lem:cosh-drift} applies with \(s=rb\), since
\(rbK\le r/B\le1\). Using \(J_r/M_{rb}=64r^2/J_r^{r-1}\), we obtain
\[
\begin{aligned}
 \frac{B^2}{c_1b_0}(\mathcal P-I)J_r
 &\le \left(\frac{C_1b_0}{c_1}r+\frac{1}{M_{rb}}\right)J_r
       -\frac{64r^2 M_{rb}^{\mathrm{top}}}{J_r^{r-1}}\\
 &\le rJ_r-r^2\big[J_r-(1-1/r)J_{r/2}\big]\\
 &=r(r-1)(J_{r/2}-J_r).
\end{aligned}
\]
The second line uses Step~1 and \(C_1b_0/c_1\le1/2\),
\(M_{rb}\ge1\), and \(r/2+1\le r\). Thus
\begin{equation}\label{eq:extreme-recursion}
 \mathcal P J_r\le (1-\lambda_r)J_r+\lambda_r J_{r/2},
 \qquad \lambda_r=\frac{c_1b_0r(r-1)}{B^2}.
\end{equation}
These are convex weights because \(c_1b_0\le a/16\) and \(2r^2\le B\)
give \(0<\lambda_r\le a/(32B)<1\).

\smallskip
\noindent\textit{Step 3. Iterate from zero.}
For \(r=1\), \(J_1=64M_b\), and \eqref{eq:iterated-drift} gives
\(\E J_1(R_t)\le128\) for every \(t\ge0\). For each subsequent power
of two \(r\), assume the bound at \(r/2\) for all times. At time zero,
\(J_r(0)=(64r^2)^{1/r}\le64\), using \(r\le2^{r-1}\). Taking
expectations in \eqref{eq:extreme-recursion} then propagates the bound
\(\E J_r(R_t)\le128\) by induction on time.

\smallskip
\noindent\textit{Step 4. Bound the mean over the largest ratings.}
Take the largest power of two \(r\) with \(2r^2\le B\). It exists
because \(B\ge2\), and maximality gives \(B<8r^2\). By the power mean
inequality and \(e^{|w|}\le2\cosh w\),
\[
 \left(\frac1q\sum_{i=1}^qe^{b|R_t|_{[i]}}\right)^r
 \le\frac1q\sum_{i=1}^qe^{rb|R_t|_{[i]}}
 \le2BM_{rb}(R_t)\le J_r(R_t)^r.
\]
Taking the \(r\)th root and then expectations proves
\eqref{eq:extreme-moment}. Jensen's inequality over the \(q\) ranks
and the ratings gives the stated mean bound.
\end{proof}

\subsection{Proof of Lemma~\ref{lem:replay}}\label{app:stability-uniqueness}
Let \(X\) be the chain from \(x\), let \(Y\) replay its matchings and
outcomes from \(y\), and write \(d_t=\|X_t-Y_t\|_2\), as in
Lemma~\ref{lem:replay}. We use a two-round contraction and the drift
of \(M_b\) to show that the distances are summable. Summability and
the regularity of the matching law then give absolute continuity
with respect to the genuine path law from \(y\).
Use \(b=b_{\max}/B\) and \(\kappa=c_1b_{\max}/(2B^2)\) in
\eqref{eq:iterated-drift}.

\smallskip
\noindent\textit{Step 1. Nonexpansion under common updates.}\par\nopagebreak[4]
For each game \(\{i,j\}\in M_t\), let
\[
 c_{ij,t}=K\int_0^1 p_\beta'\bigl(
 (1-u)(Y_{i,t}-Y_{j,t})+u(X_{i,t}-X_{j,t})\bigr)\,du.
\]
Subtracting the two rating updates gives
\[
 X_{t+1}-Y_{t+1}=\mathcal J_t(X_t-Y_t),
\]
where \(\mathcal J_t\) acts on each matched pair by
\[
 (\mathcal J_tw)_i=(1-c_{ij,t})w_i+c_{ij,t}w_j
\]
and symmetrically for \(j\). The transformation preserves the sum of the
coordinates, and for any vector \(w\),
\begin{equation}\label{eq:common-game-contraction}
 \|w\|_2^2-\|\mathcal J_tw\|_2^2=
 2\sum_{\{i,j\}\in M_t}c_{ij,t}(1-c_{ij,t})(w_i-w_j)^2 .
\end{equation}
Since \(0<c_{ij,t}\le K\beta/4\le1\), the transformation cannot increase
the norm. In particular, \(d_{t+1}\le d_t\).

\smallskip
\noindent\textit{Step 2. Two-round contraction on compact sets.}\par\nopagebreak[4]
To obtain a uniform contraction estimate on compact sets, we consider
two successive rounds. At the critical value \(K\beta=4\), if both
rating vectors are zero, every coefficient \(c_{ij,t}\) equals one.
The transformation \(\mathcal J_t\) then exchanges the coordinates of
each pair and preserves every Euclidean norm. Taking two rounds avoids
this degeneracy.

Suppose first that \(X_t\ne0\). Since \(X_t\) is centered, it has at
least two distinct ratings. In the graph joining players with unequal
ratings, two players with the same rating share a neighbor of a
different rating. The graph is therefore connected, so for every
centered unit vector \(w\), some edge \(\{i,j\}\) satisfies \(w_i\ne w_j\).
On this edge, the gap in the integral defining \(c_{ij,t}\) is nonzero
near its \(X_t\) endpoint. Since \(p_\beta'\) attains its maximum only
at zero, \(0<c_{ij,t}<1\). Lemma~\ref{lem:matching-regularity}(ii)
gives positive probability that the edge is played, and
\eqref{eq:common-game-contraction} then gives strict contraction.

If \(X_t=0\), every player gains or loses \(K/2\) in the first round,
so \(X_{t+1}\ne0\). Condition on the first-round matching and outcomes.
If \(\|\mathcal J_t w\|_2=1\), apply the preceding argument to the
centered unit vector \(\mathcal J_t w\) in the second round. If the
first round contracts, Step 1 preserves that strict inequality in
the second round. For both \(X_t\ne0\) and \(X_t=0\), every centered
unit vector \(w\) therefore satisfies
\[
 \E[\|\mathcal J_{t+1}\mathcal J_tw\|_2\mid X_t,Y_t]<1.
\]
This conditional expectation is continuous in the two states and \(w\),
since it is a finite sum over matchings and outcomes, with continuous
matching probabilities by Lemma~\ref{lem:matching-regularity}(i) and
continuous rating updates.

Put \(D=d_0\). Among the two states, the condition \(M_b\le3\)
confines the first to a compact set. Requiring the second state to
lie within distance \(D\) of the first gives a compact set of state
pairs. On this set and the centered unit sphere, the continuous
conditional expectation above attains a maximum \(1-\eta<1\).
Step 1 gives \(d_t\le D\) for every \(t\). Thus whenever
\(M_b(X_t)\le3\), we can apply the bound to the normalized
discrepancy when \(d_t>0\), obtaining
\begin{equation}\label{eq:local-contraction}
 \E[d_{t+2}\mid X_t,Y_t]\le(1-\eta)d_t
 \qquad\text{whenever }M_b(X_t)\le3.
\end{equation}
The inequality also holds when \(d_t=0\).

\smallskip
\noindent\textit{Step 3. Summability of the distances.}\par\nopagebreak[4]
At levels \(M_b(X_t)\le3\), we use contraction of the distance.
Above level 3, we use the drift of \(M_b\), since \(2-M_b(X_t)\le-1\)
there.

Put \(\lambda=1-(1-\kappa)^2\), \(A_D=2\lambda/\eta\), and
\(H_t=d_t(M_b(X_t)+A_D)\). By nonexpansion and the two-round version
of \eqref{eq:iterated-drift}, and then by \eqref{eq:local-contraction},
we have the respective bounds
\[
\begin{aligned}
 \E[d_{t+2}M_b(X_{t+2})\mid X_t,Y_t]
 &\le d_t\bigl(M_b(X_t)+\lambda(2-M_b(X_t))\bigr),\\
 A_D\E[d_{t+2}\mid X_t,Y_t]
 &\le A_D d_t-2\lambda d_t\mathbf1_{\{M_b(X_t)\le3\}}.
\end{aligned}
\]
The second bound uses nonexpansion above level 3. Adding gives
\[
\begin{aligned}
 \E[H_{t+2}\mid X_t,Y_t]-H_t
 &\le\lambda d_t\bigl(2-M_b(X_t)-2\mathbf1_{\{M_b(X_t)\le3\}}\bigr)\\
 &\le-\lambda d_t,
\end{aligned}
\]
where on the compact set the last inequality follows from \(M_b\ge1\).

Summing over even times and using \(d_{2k+1}\le d_{2k}\), we obtain
\[
 \E\sum_{t\ge0}d_t\le\frac{2d_0(M_b(x)+A_D)}{\lambda}.
\]
This proves part (i) of the lemma.

\smallskip
\noindent\textit{Step 4. Absolute continuity of the replay.}\par\nopagebreak[4]
We now construct a genuine chain \(\widetilde Y\) started from \(y\)
that follows the replay as long as it accepts the matchings of \(X\).

For each round, define
\[
 r_t=\min\left\{1,
 \frac{\mathcal Q_{Y_t}(M_t)}{\mathcal Q_{X_t}(M_t)}
 \right\}.
\]
Until the first rejection, use fresh uniform variables, independent of
the matchings and outcomes of \(X\) and of each other, to accept the
proposed matching \(M_t\) with probability \(r_t\). On acceptance,
copy the outcomes of \(X\). On rejection, draw a matching from the
normalized positive part of \(\mathcal Q_{Y_t}-\mathcal Q_{X_t}\),
sample fresh outcomes, and let \(\widetilde Y\) evolve independently
thereafter. When the two matching laws coincide, acceptance is
certain and no residual draw is needed.

Before the first rejection, the conditional probability of using a
given matching \(M\), given the history up to the beginning of round
\(t\), is
\[
 \begin{aligned}
 &\min\{\mathcal Q_{X_t}(M),\mathcal Q_{Y_t}(M)\}\\
 &\quad+\bigl(\mathcal Q_{Y_t}(M)-\mathcal Q_{X_t}(M)\bigr)_+
 =\mathcal Q_{Y_t}(M).
 \end{aligned}
\]
The acceptance test depends only on the states and the proposed
matching. Given an accepted matching, the copied outcomes therefore
have the usual skill-dependent law. The same outcome law is used on
rejection, so \(\widetilde Y\) has path law \(\mathbb P_y\).

By Lemma~\ref{lem:matching-regularity}(ii), every \(r_t\) is positive.
Along the original replay, which continues even after a rejection, Lemma~\ref{lem:matching-regularity}(i) gives
\[
 \E[1-r_t\mid X_t,Y_t]
 =\|\mathcal Q_{X_t}-\mathcal Q_{Y_t}\|_{\mathrm{TV}}
 \le\frac{\sqrt N}{\delta}d_t .
\]
By Step 3, \(\sum_t(1-r_t)<\infty\) almost surely. Since
\(-\log r\le2(1-r)\) for \(r\ge1/2\) and every \(r_t>0\),
\[
 \prod_{t\ge0} r_t>0
 \qquad\text{almost surely}.
\]
Conditional on the full sequence of matchings and outcomes of \(X\),
this product is the probability that no matching is ever rejected.
On that event, \(\widetilde Y\) agrees with the replay at every time.
Consequently, for any Borel set \(\mathcal A\) of paths,
\[
 \mathbb P_y(\mathcal A)\ge
 \E\left[\mathbf1_{\{Y\in\mathcal A\}}\prod_{t\ge0}r_t\right].
\]
Positivity of the product gives \(\mathbb P(Y\in\mathcal A)=0\)
whenever \(\mathbb P_y(\mathcal A)=0\).
\hfill\(\square\)

\subsection{Equivalence of the arrival and virtual-location rules}
\label{app:arrival-equivalence}
Fix a rating vector. The arrival and virtual-location rules of
Section~\ref{sec:batches} can be constructed from common random draws
so that their matchings agree almost surely. In particular, the two
rules give the same matching law conditional on the ratings and bands.

\begin{proof}
\emph{Common draws.}
Use the Poisson bands and uniform batch allocation of
Section~\ref{sec:batches}. Independently, draw one uniform variable
\(U_i\) on \((0,1)\) for each player, with all draws independent.
Use \(U_i\) as the fractional position of \(Z_i\) within the band
containing \(R_i\). Form an arrival list by sorting each batch by
\(U_i\) and concatenating the batches in their prescribed order.

\emph{Uniform arrival order.}
Each list specifies one allocation and one order within every batch.
The allocation has probability \(\prod_g n_g!/N!\). Conditional on
it, the orders within the batches are independent and uniform, with
joint probability \(1/\prod_g n_g!\). Every list thus has probability
\(1/N!\). The list is independent of the bands, as are the allocation
and the uniform draws used to construct it. Splitting the list into
batches of the prescribed sizes recovers the allocation.

\emph{Agreement of the matchings.}
Within each batch, sorting by \(Z_i\) orders the bands from left to
right and orders players in the same band by \(U_i\), since they share
the band's endpoints. The arrival rule orders the bands in the same
way and preserves the order of the \(U_i\) within each band. Thus
pairing consecutive players gives identical matchings whenever the
\(U_i\) are distinct and all bands are bounded, an event of probability
one. On this event the construction works for every rating vector.
\end{proof}


\specialsection*{Statement on AI use}
Generative AI (ChatGPT, OpenAI) was used in research planning,
exploration and formulation of mathematical ideas, drafting and
checking of mathematical arguments and proofs, implementation and
testing of the simulation and replication code, numerical analysis
and preparation of figures and tables, literature searches and
bibliographic checks, and drafting and revision of the manuscript
and its LaTeX source. The author takes responsibility for the
contents of the manuscript and the replication materials.

\specialsection*{Funding and competing interests}
No specific funding was received for this work.
The author declares no competing interests.

\bibliographystyle{spr-ims-number}
\bibliography{references}
\end{document}